\documentclass[11pt]{amsart}
\usepackage{amsmath,amssymb,amsthm,graphicx, comment}
\usepackage[margin=1in]{geometry}
\usepackage[hidelinks]{hyperref}

\numberwithin{equation}{section}

\newtheorem{theorem}{Theorem}[section]
\newtheorem{lemma}[theorem]{Lemma}
\newtheorem{corollary}[theorem]{Corollary}
\newtheorem{prop}[theorem]{Proposition}
\newtheorem{prob}[theorem]{Problem}
\theoremstyle{definition}
\newtheorem{definition}[theorem]{Definition}
\newtheorem{example}[theorem]{Example}
\newtheorem{remark}[theorem]{Remark}

\providecommand{\wh}{\widehat}
\providecommand{\wt}{\widetilde}
\providecommand{\bbc}{{\mathbb{C}}}
\providecommand{\bbq}{{\mathbb{Q}}}
\providecommand{\bbr}{{\mathbb{R}}}
\providecommand{\bbz}{{\mathbb{Z}}}
\providecommand{\bbf}{\mathbb F}
\providecommand{\calk}{{\mathcal{K}}}

\newcommand{\HFK}{\mathit{H\!F\!K}}
\newcommand{\HF}{\mathit{H\!F}}
\newcommand{\CFK}{\mathit{C\!F\!K}}

\newcommand{\midhat}{{\raisebox{-0.55ex}{$\widehat{\phantom{x}}$}}}

\newcommand{\set}[1]{\left\{ #1 \right\}}

\newcommand{\abs}[1]{\left| {#1}\right|}

\title{Torsion in Heegaard Floer homology}

\author{Zhechi Cheng}
\address{School of Mathematics and Statistics, Wuhan University, Wuhan, Hubei, 430072, China}
\email{zcheng@whu.edu.cn}
\author{Zhenkun Li}
\address{Academy of Mathematics and Systems Science\\Chinese Academy of Sciences, Beijing, 100190, China}
\email{zhenkun@amss.ac.cn}
\author{Jiajun Wang}
\address{LMAM, School of Mathematical Sciences, Peking University, Beijing, 100871, China}
\email{wjiajun@pku.edu.cn}

\begin{document}
\begin{abstract}
For any integer $n\geq 2$, we construct a knot in $S^3$ whose hat knot Floer homology with $\bbz$ coefficients has a direct summand of $\mathbb{Z}/n\mathbb{Z}$. Taking the connected sum with the figure-eight knot gives a knot with such a summand in the hat, minus and plus versions. For the integral homology sphere obtained by $+1$-surgery on this connected sum, we obtain a $\mathbb{Z}/n\mathbb{Z}$-summand in the same three versions of Heegaard Floer homology. These results answer all three parts of Problem 3.54 on Kirby's $K3$ list affirmatively and Problem 3.56(a) negatively.

Together with the results of Jabuka and Mark and of Faulkner Valiente and Miller Eismeier on $\Sigma_g\times S^1$, we obtain examples with a $\mathbb{Z}/n\mathbb{Z}$-summand in all four versions, including infinity, of both Heegaard Floer homology and knot Floer homology.

\end{abstract}

\maketitle

\section{Introduction}\label{sec:intro}

Heegaard Floer homology is a $3$-manifold invariant defined by Ozsv\'ath and Szab\'o \cite{OS04a,OS04b}. The theory is defined over $\bbz$, and a natural question is whether its hat version $\wh{\HF}(Y)$ is always torsion free. The same question arises for the knot Floer homology $\wh{\HFK}(K)$ for knots in $S^3$ introduced by Ozsv\'ath and Szab\'o \cite{OSknot}, and independently by Rasmussen \cite{R1865}. These questions appear in Kirby's $K3$ list.

\begin{prob}[Problem 3.54, \cite{BKR26}]\
\begin{enumerate}
\item Is there a closed 3-manifold $M$ whose Heegaard Floer homology $\wh{\HF}(M;\bbz)$ has torsion?
\item  Is there a rational homology 3-sphere $M$ for which $\wh{\HF}(M;\bbz)$ has torsion?
\item  Is there a knot $K\subset S^3$ whose knot Floer homology $\wh{\HFK}(S^3,K; \bbz)$ has torsion?
\end{enumerate}
\end{prob}

We use integral coefficients unless indicated otherwise. On grids we use the signs of Gallais \cite{Gallais08}, and for closed manifolds we use the preferred Ozsv\'ath--Szab\'o orientation system on each prime factor \cite[Theorem 10.12]{OS04b}, with compatible product orientations under connected sum. 
Our main result is the following:

\begin{theorem}\label{thm:main}
Let $Y$ be a closed, connected, oriented three-manifold. For any integer $n\ge 2$, there exists a null-homologous knot $K$ in $Y$ such that $\HFK^\circ(Y,K)$ has a $\bbz/n\bbz$-summand for any $\circ\in\{\midhat,-,+\}$.
\end{theorem}

\begin{figure}
\centering
\includegraphics[width=\linewidth]{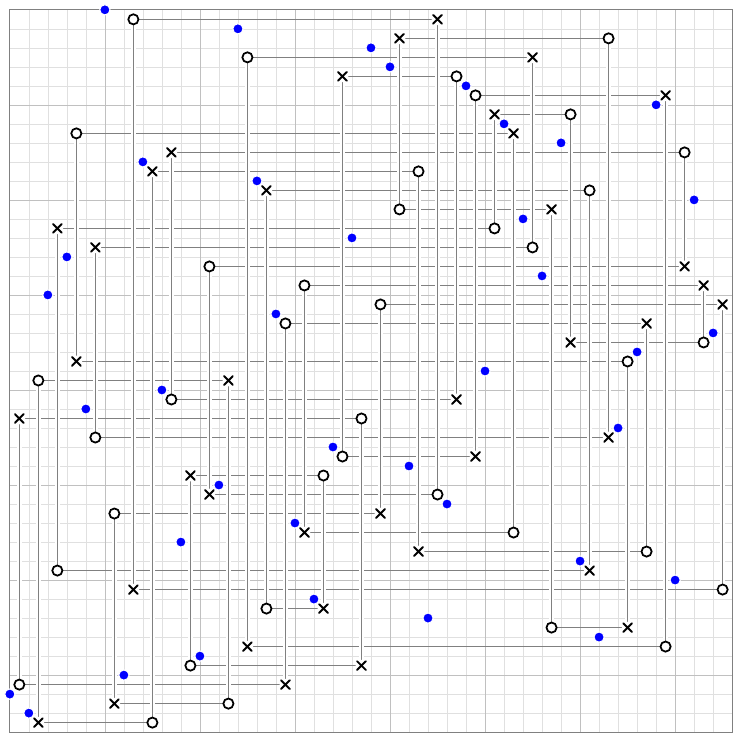}
\caption{A $38\times38$ knot grid. The blue dots form a state with coefficient $+1$ in the integral cycle $Z$ of Section \ref{sec:small}.}
\label{fig:grid38}
\end{figure}

For each integer $n\ge 2$, let $\calk_n$ denote the set of isotopy classes of knots $K\subset S^3$ for which
$$\wh{\HFK}(S^3,K)\cong \mathbb Z/n\mathbb Z \oplus A$$
as abelian groups, for some abelian group $A$. Here we take the direct sum over all Maslov and Alexander gradings. A knot $K\in\calk_n$ is called a $\mathcal{K}_n$-knot. The $38\times38$ grid diagram in Figure \ref{fig:grid38} provides a $\mathcal{K}_2$-knot.

For a prime $p$ and $K\in\calk_p$, the universal coefficient theorem gives
$$
 \dim_{\bbf_p}\wh{\HFK}(S^3,K;\bbf_p)
 > \dim_{\bbq}\wh{\HFK}(S^3,K;\bbq).
$$
Such a rank difference has not been previously observed for knots in $S^3$.

In Section \ref{sec:knot}, we construct a knot in $\calk_n$ by realizing a simplicial chain complex as a summand of a grid complex. For other versions, let $C=\CFK^\infty(Y,K)$ be the $(i,j)$-filtered complex of a null-homologous knot $K\subset Y$ \cite[Section 3.1]{OSknot}, and write $\wh C=C\{i=0\}$, $C^-=C\{i\le0\}$, $C^+=C\{i\ge0\}$ and $C^\infty=C$.
Their homologies are the corresponding Heegaard Floer groups, up to the overall shift from our choice of the minus cutoff. 
In each case, the homology of the associated graded complex with respect to $j$ gives the corresponding knot Floer group. By taking connected sums, we have

\begin{prop}\label{cor:pm}
Let $4_1$ be the figure-eight knot. For a $\calk_n$-knot $K$, let $J$ denote the connected sum $K\#4_1$.
For any $\circ\in\{-,+\}$, there is an isomorphism of abelian groups
$$\HFK^\circ(S^3,J)\cong\HFK^\circ(S^3,K)\oplus\wh{\HFK}(S^3,K)\oplus\wh{\HFK}(S^3,K).$$
Consequently, both $\HFK^-(S^3,J)$ and $\HFK^+(S^3,J)$ have a $\bbz/n\bbz$-summand.
\end{prop}

For knots in general three-manifolds, we give examples using \emph{local knots}.
A knot in $Y$ is \emph{local} if it lies in a $3$-ball in $Y$. Let $O$ be the unknot in a ball in $Y$.
For a knot $K\subset S^3$, the connected sum $(Y,O)\#(S^3,K)$ is a local knot, denoted by $K_Y$.

\begin{prop}\label{cor:local}
Let $Y$ be a closed, connected, oriented three-manifold. For a $\calk_n$-knot $K$, let $J=K\#4_1$. Then $\HFK^\circ(Y,J_Y)$ has a $\bbz/n\bbz$-summand for every $\circ\in\{\midhat,-,+\}$.
\end{prop}

For the infinity version, observe that $C\{j=0\}$ is the hat complex of $Y$ with basepoint $z$, since its differential counts disks with $n_z=0$.
Multiplication by $U^{-\ell}$ identifies $C\{j=0\}$ with $C\{j=\ell\}$.
Taking the direct sum over $\ell\in\bbz$ gives
\begin{equation}\label{eqt:infinity}
 \HFK^\infty(Y,K)\cong\wh{\HF}(Y)\otimes_\bbz\bbz[U,U^{-1}].
\end{equation}

Let $P_g=\Sigma_g\times S^1$. Jabuka and Mark \cite{JM08Surface} showed that $\wh{\HF}(P_g)$ is torsion free, while for $g\ge 3$ the other three versions of Heegaard Floer homology of $P_g$ have $2$-torsion.
For the infinity version, Faulkner Valiente and Miller Eismeier \cite[Corollary 1.8]{FVME25Lefschetz} showed that $\HF^\infty(P_g)$ has a $(\bbz/n\bbz)[U,U^{-1}]$-summand for $g\ge 2n-1$.

\begin{theorem}\label{thm:closed}
Fix $n\ge2$ and $K\in\calk_n$. The integral homology sphere $Y=S^3_{+1}(K\#4_1)$ has a $\bbz/n\bbz$-summand in $\HF^\circ(Y)$ for any $\circ\in\{\midhat,-,+\}$.

For $g\ge 2n-1$, let $\widetilde Y=Y\#P_g$. Then, for any local knot $K_0\subset\widetilde Y$, both $\HF^\circ(\widetilde Y)$ and $\HFK^\circ(\widetilde Y,K_0)$ have a $\bbz/n\bbz$-summand for any $\circ\in\{\midhat,-,+,\infty\}$.
\end{theorem}

Theorems \ref{thm:main} and \ref{thm:closed} give affirmative answers to all three parts of \cite[Problem 3.54]{BKR26}. Our torsion examples also give a negative answer to \cite[Problem 3.56(a)]{BKR26}, as follows.

\begin{corollary}\label{cor:SWF}
For $Y=S^3_{+1}(K\#4_1)$ as in Theorem \ref{thm:closed}, the underlying Seiberg-Witten Floer spectrum $SWF(Y)$ is not a wedge of sphere spectra.
Hence it cannot be $S^1$-equivariantly a wedge of representation spheres.
\end{corollary}

Torsion in instanton Floer homology have been studied. For closed three-manifolds, Li and Ye \cite{LY3016} showed that $I^\#(S_r^3(K); \bbz)$ has 2-torsion for any $0<\abs{r}\leqslant 2g(K) - 1$, which is quite different from the hat Heegaard Floer homology. For knots in $S^3$, the reduced singular instanton Floer homology (defined in \cite{KM1031}) is conjectured to be isomorphic to $\widehat{\HFK}$ over $\bbc$. But no torsion has been identified in instanton Floer homology with integral coefficients. It would be interesting to study whether our examples would have torsion in the reduced singular instanton Floer homology as well.

\vspace{10pt}

We briefly recap the signs in Heegaard Floer theory. Heegaard Floer theory has often been used over $\bbf_2$ in recent years, but Ozsv\'ath and Szab\'o originally defined it over $\bbz$ by choosing coherent orientations on moduli spaces of holomorphic disks \cite[Section 3.6]{OS04a}.
For a fixed $\mathrm{Spin}^c$ structure on $Y$, there are $2^{b_1(Y)}$ equivalence classes of orientation systems and thus one such class for our integral homology sphere in Theorem \ref{thm:closed}.
More recently, Abouzaid and Manolescu defined Heegaard Floer theory over $\bbz$ using canonical orientations that determine a coherent orientation system \cite{AM25Orientations}. For $b_1(Y)>0$ we do not assume a general identification of that system with the one selected by the fully twisted infinity calculation in \cite[Theorem 10.12]{OS04b}.
This distinction does not arise for the knots in $S^3$ or their integral homology sphere surgeries considered here.

Our computations use \emph{grid homology}, which Manolescu, Ozsv\'ath, and Sarkar originally defined over $\bbf_2$ to compute knot Floer homology \cite{MOS09Grid}. Signs were later added to lift the theory to $\bbz$ by Manolescu, Ozsv\'ath, Szab\'o, and Thurston in \cite[Theorem 4.2]{MOST}. These signs are equivalent to the signs of Gallais \cite{Gallais08}, which we will use for our construction.
For knots, Sarkar identified signed fully blocked grid homology with hat knot Floer homology with extra tensor factors \cite[Theorem 3.10]{Sarkar11Signs}. We refer the reader to \cite{OSS15Grid} for a detailed exposition of grid homology, especially the discussion of signs in Chapter 15. Abouzaid and Manolescu also identify the grid signs with their canonical orientations in \cite[Remark 7.10]{AM25Orientations}.

A grid diagram of size $m$ has $m!$ generators in its chain complex, so it is impractical to compute its full grid homology even for our $38\times38$ diagram. We only count certain rectangles incident to selected states. We can first reduce the number of rectangles by using planar grid diagrams, where we count only rectangles contained in the square \cite[Section 2.1]{LOT09Planar}. There is at most one rectangle for each pair of states.
In the unmarked planar grid, the differential counts the downward covers in the strong Bruhat order on $S_m$ \cite[Section 3.2]{MS25KnotFloerSpectrum}.
By adding marks, the rectangles we count are further reduced.

An earlier search led us to the $8\times8$ grid for $6_2$ in Section \ref{sec:toy}. Its grid complex contains the simplicial chains of a triangulation of $\bbr P^2$, but an additional state fills the loop representing the $2$-torsion class. We instead look for certain simplicial chains in the complex of the Bruhat order on $S_m$. We then add rows and columns so that the simplicial chains remain a direct summand when we add back the boundary to obtain an actual toroidal grid diagram. To verify the $38\times38$ example in Section \ref{sec:small}, we count rectangles at only $722{,}526$ of the $38!$ grid states.

The paper is organized as follows. In Section \ref{sec:knot}, we prove the grid realization theorem. In Section \ref{sec:examples}, we give explicit diagrams and verifiable certificates. In Section \ref{sec:surgery}, we prove the assertions about the other versions, local knots and closed three-manifolds.

\subsection*{AI declaration}
The authors used Codex to help compute homology, search for and simplify grid diagrams, make figures, check the grammar, and prepare the list of generators. The authors independently checked the computational results it produced and take full responsibility for the manuscript.

\subsection*{Acknowledgements}
We thank Mohammed Abouzaid, Siqi He, Robert Lipshitz and Fan Ye for helpful conversations.

The first named author is partially supported by NSFC grant 12401087. The third named author is partially supported by the National Key R\&D Program of China 2025YFA1017500 and NSFC grant 12131009.

\clearpage
\section{From simplicial complexes to grid complexes}\label{sec:knot}

Let $\mathcal G$ be a toroidal grid diagram of size $m$ with one $X$ and one $O$ in each row and column \cite[Definition 3.1.1]{OSS15Grid}. Denote the horizontal and vertical circles by $\alpha_j$ and $\beta_i$, respectively. For a grid state $\mathbf x\in\mathbf S(\mathcal G)$, set $\sigma_{\mathbf x}(i)=j$ when $\alpha_j\cap\beta_i\in\mathbf x$.
The fully blocked grid complex $\wt{GC}(\mathcal G)$ is freely generated over $\bbz$ by $\mathbf S(\mathcal G)$. Each $r\in\operatorname{Rect}^{\circ}(\mathbf x,\mathbf y)$ disjoint from $\mathbb O\cup\mathbb X$ contributes $S(r)\mathbf y$ to $\partial\mathbf x$.
Here $\mathbb O,\mathbb X$ are the marking sets.
A rectangle in $\operatorname{Rect}^{\circ}(\mathbf x,\mathbf y)$ has interior disjoint from $\mathbf x$. Replacing its southwest and northeast corners in $\mathbf x$ by the other two gives $\mathbf y$. The differential has bidegree $(-1,0)$ in the Maslov and Alexander gradings, respectively.
We denote its homology by $\wt{GH}(\mathcal G)$ \cite[Section 4]{OSS15Grid}.

A \emph{sign assignment} $S$ assigns a sign $S(r)\in\{\pm1\}$ to each rectangle $r$, independently of the markings.
It gives opposite products for two decompositions of a domain into two rectangles through different intermediate states. On horizontal and vertical annuli the products are $+1$ and $-1$, respectively. These rules determine $S$ up to \emph{gauge equivalence}, generated by reversing the signs of all rectangles incident to a state \cite[Section 15]{OSS15Grid}.
We specify $S$ for our state lists in Section \ref{sec:examples}.

\subsection{Bipartite graphs and simplicial complexes}
Let $\Gamma$ be a finite simple bipartite graph with no isolated vertices, with vertex set $V=V_+\sqcup V_-$ and edge set $E$. Each edge $e$ has two \emph{poles} $p_e^+=(e,+)$ and $p_e^-=(e,-)$, one at each endpoint. Note that multiple poles may represent a single point of $V$: say, for example that $v_+$ are connected by two edges $e_1$ and $e_2$, then we have two different poles $p^+_{e_1}$ and $p^+_{e_2}$ over same point $v_+\in V_+$.

For a vertex $v\in V_\epsilon$, define the \emph{forbidden set} associated to $v$ as follows:
\begin{equation}
	F_v = \set{p_e^\epsilon\,\big|\, \text{$e$ is incident to $v$}}.
\end{equation}

We now define a simplicial complex $\Delta_{\Gamma}$ out of the graph $\Gamma$. First, all vertices of $\Delta_{\Gamma}$ are poles of $\Gamma$ defined as above. Furthermore, a set of poles $\sigma$ form a simplex of $\Delta_\Gamma$ precisely when it satisfies both of conditions below.
\begin{enumerate}
	\item For any edge $e\in E$, $\{p_e^+,p_e^-\}\not\subseteq \sigma$.
	\item For any vertex $v\in V$$\sigma$, $F_v\not\subseteq \sigma$.
\end{enumerate}

The following theorem realizes the augmented chain complex of $\Delta_\Gamma$ as a direct summand of the knot grid complex of a well-chosen knot. In Section \ref{sec:proof}, we choose a suitable $\Gamma$ to obtain the desired torsion for Theorem \ref{thm:main}.
\begin{theorem}\label{thm:closure-graph-realization}
	Suppose $\Gamma$ is a finite simple bipartite graph with no isolated vertices. Let $\Delta_{\Gamma}$ be defined as above and $\widetilde{C}^{\rm Simp}_*(\Delta_{\Gamma})$ be the classical augmented simplicial chain complex of $\Delta_{\Gamma}$, with the empty simplex generating the degree-$(-1)$ summand. Then, there exist a knot $K\subset S^3$, a grid diagram $\mathcal G$ of $K$, and an injective chain map
	$$
		\iota: \widetilde{C}^{\rm Simp}_*(\Delta_{\Gamma})\to \widetilde{GC}(\mathcal G)
	$$
	preserving degrees up to an overall Maslov grading shift. Furthermore, each simplex $\sigma$ of $\Delta_{\Gamma}$ is mapped to a grid state up to sign, and the natural projection $\pi: \widetilde{GC}(\mathcal G)\to \operatorname{im}\iota$ is also a chain map.
\end{theorem}

\subsection{A planar grid}\label{subsec:planar-coordinates}
Fix $\Gamma=(V_+\sqcup V_-,E)$ as above. Assume $E\ne\varnothing$ for the planar construction. We treat the empty graph in Section \ref{sec:signs}. We first construct a planar grid $\mathcal G_p$ and its base state. Here we count only rectangles contained in the grid, with vertices on the integer lattice. Fix orderings
$$
	V_+=\{v_1^+,\ldots,v_{|V_+|}^+\},\qquad V_-=\{v_1^-,\ldots,v_{|V_-|}^-\},
$$
and define the adjacency matrix (for $v_i^+\in V_+$ and $v_{j}^-\in V_-$)
$$
	A = (A_{i,j}),\text{ where }A_{i,j} =\begin{cases}
		1 & \{v^+_{i},v^-_{j}\} \in E\\
		0 & \text{otherwise}
	\end{cases}.
$$
For each $i$ and $j$, we introduce the degrees of the vertices:
$$
	{\rm deg}(v_i^+) = \sum_{k=1}^{|V_-|}A_{i,k}\text{ and }{\rm deg}(v_j^-) = \sum_{k=1}^{|V_+|}A_{k,j},
$$
and further define
$$
	R_i = \sum_{k<i}({\rm deg}(v_k^+)+1)\text{ and }C_j = |V_+| + \sum_{k<j}({\rm deg}(v_k^-) + 1).
$$
We include the terminal values $R_{|V_+|+1}=|E|+|V_+|$ and $C_{|V_-|+1}=|E|+|V|$. These values are used to group rows and columns as in Definition \ref{defn: group index}. For a pair $(i,j)$ such that $A_{i,j} = 1$, we further introduce
\begin{equation}\label{eq: h and v}
	h_{i,j} = \sum_{k\leq j}A_{i,k}\text{ and }v_{i,j} = \sum_{k<i} A_{k,j}.
\end{equation}
We will use these data to describe how to map simplices of $\Delta_{\Gamma}$ into grid states on the planar grid.

Put $s=|E|+|V|$ and take $[0,s-1]\times[1-s,0]$ as the underlying region of $\mathcal G_p$.

\begin{definition}\label{defn: planar grid data}
A grid line is a horizontal or vertical line with integral $y$- or $x$-coordinates within the grid region. A grid state can be expressed in either of the two ways:
\begin{itemize}
	\item A permutation $\tau:\{0,\cdots,s-1\}\to\{0,\cdots,s-1\}$
	\item A set of $s$ intersection points of grid lines, with no two points on the same grid line.
\end{itemize}
Explicitly, from a permutation $\tau$ we build the grid state $x_{\tau} = \{(\tau(k),-k)~|~k=0,\cdots,s-1\}$, and vice versa. We often write $\tau$ for $x_\tau$.

A planar rectangle from $x_1$ to $x_2$ has its southwest and northeast corners in $x_1$ and its northwest and southeast corners in $x_2$. The states agree away from these corners. The rectangle is \emph{empty} if its interior contains no point of either state, and \emph{unblocked} if its interior contains no mark.
\end{definition}
With this choice of row coordinates, an empty rectangle gives a downward cover in the Bruhat order (Lemma \ref{lem:inversion-transposition}).

Recall our goal is to find a grid state for each simplex. First, for the empty simplex $\sigma = \emptyset$, we define the base permutation (grid state) $\tau_{\emptyset}$ by
\begin{equation}\label{eq: base permutation}
\tau_{\emptyset}(k)=
\begin{cases}
(i-1),
  & k=R_i,\quad 1\le i\le |V_+|,\\[2mm]
(C_j+v_{i,j}),
  & k=R_i+h_{i,j},\quad A_{i,j}=1,\\[2mm]
(C_j+{\rm deg}(v_j^-)),
  & k=|E|+|V_+|+j-1,\quad 1\le j\le |V_-|.
\end{cases}
\end{equation}
Note that for a fixed $j$, there are precisely ${\rm deg}(v_j^-)$ many $i$'s with $A_{i,j} = 1$, and hence, from \eqref{eq: h and v}, the corresponding values $v_{i,j}$ exhaust the set $\{0,\cdots,{\rm deg}(v_j^-) - 1\}$. Also, we have the identity $C_{j+1} = C_j + {\rm deg}(v_j^-) + 1$. Similarly, for a fixed $i$, there are precisely ${\rm deg}(v_i^+)$ many $j$'s with $A_{i,j} = 1$, and the corresponding values $h_{i,j}$ exhaust $\{1,\cdots, {\rm deg}(v_i^+)\}$, and also $R_{i+1} = R_i + {\rm deg}(v_i^+) + 1$. This verifies that $\tau_{\emptyset}$ is indeed a well-defined permutation on $\{0,\cdots,s-1\}$.

In order to assist later proofs, we introduce the following groupings of the rows and columns.
\begin{definition}\label{defn: group index}
	For an integer $0\leq k < s$, we define its {\it row group index and column group index} as
	$$
		{\rm g}^R(k) = \begin{cases}
			i & R_i\leq k < R_{i+1}\\
			|V_+| + j & k = |E| + |V_+| + j - 1
		\end{cases}\text{ and }
		{\rm g}^C(k) = \begin{cases}
			k+1 & 0\leq k < |V_+|\\
			|V_+| + j & C_j \leq k < C_{j+1}
		\end{cases}
	$$
	We say that grid points of $\mathcal G_p$ with the same row and column group indices form a {\it block}. See Figure \ref{fig: minimal example, graph, simplical complex, planar grid} (c) as an illustration.
\end{definition}

Points of the grid state $\tau_{\emptyset}$ are fully separated into blocks, with the help of the above group indices. The distribution of $s = |E| + |V_+| + |V_-|$ points of $\tau_{\emptyset}$ among blocks can be conceptually described as follows:
\begin{itemize}
	\item Each block contains at most one point.
	\item Diagonal blocks always contain one point.
	\item Blocks in the bottom-left half do not contain any points.
	\item A top-right block contains a point if and only if it corresponds to an edge $e\in E$ of the graph $\Gamma$.
\end{itemize}
More precisely, we have the following.
\begin{lemma}\label{lem: grid point distribution}
	For any pair $(a,b)$ with $1\leq a,b \leq |V_+| + |V_-|$, there is at most one $k\in\{0,\cdots,s - 1\}$ such that
	$$
		{\rm g}^R(k) = a \text{ and } {\rm g}^C(\tau_{\emptyset}(k)) = b.
	$$
	More precisely, for such a pair $(a,b)$ there exists $k$ such that
	$$
		{\rm g}^R(k) = a \text{ and } {\rm g}^C(\tau_{\emptyset}(k)) = b
	$$
	if and only if one (and only one) of the following conditions holds:
	\begin{itemize}
		\item We have $1\leq a,b\leq |V_+|$ and $a=b$.
        \item We have $|V_+|+1\leq a,b\leq |V_+|+|V_-|$ and $a=b$.
        \item We have $1\leq a\leq |V_+|$, $|V_+|+1\leq b\leq |V_+|+|V_-|$, and $A_{a,b-|V_+|}=1$.
	\end{itemize}
\end{lemma}
\begin{proof}
	This is a straightforward verification based on \eqref{eq: base permutation} and Definition \ref{defn: group index}.
\end{proof}

In each group the base state orders its points by the opposite group index.
\begin{lemma}\label{lem: grid points of tau_emptyset are well positioned}
	Suppose $(i,j)$ is a pair such that $A_{i,j} = 1$. Then the following hold.
	\begin{itemize}
		\item We have ${\rm g}^C(\tau_{\emptyset}(R_i + h_{i,j} - 1)) < {\rm g}^C(\tau_{\emptyset}(R_i + h_{i,j}))$
		\item We have ${\rm g}^R(\tau_{\emptyset}^{-1}(C_j + v_{i,j})) < {\rm g}^R(\tau_{\emptyset}^{-1}(C_j + v_{i,j} + 1))$
	\end{itemize}
\end{lemma}

\begin{proof}
Within row group $i$ the point in singleton column $i-1$ comes first, followed by the incident edges in increasing order of $j$. Within column group $|V_+|+j$ the incident edges occur in increasing order of $i$, followed by the point in the singleton row. This follows from \eqref{eq: h and v} and \eqref{eq: base permutation}.
\end{proof}

\begin{example}\label{exmp: minimal example}
Start from a simple bipartite graph
$$
	V_+=\{v_1^+,v_2^+\},\qquad V_-=\{v_1^-,v_2^-\},\qquad E=\{e_{11},e_{12},e_{22}\},
$$
where $e_{ij}=\{v_i^+,v_j^-\}$. We build the simplicial complex $\Delta_{\Gamma}$ as
$$
\Delta_\Gamma
=
\{\varnothing,\{a\},\{b\},\{c\},\{d\},
\{a,c\},\{a,d\},\{b,d\}\},
$$
where
$$
	a=p_{e_{11}}^+,\qquad b=p_{e_{12}}^+,\qquad c=p_{e_{12}}^-,\qquad d=p_{e_{22}}^-.
$$
We then build a planar grid of size $s = |E| + |V| = 7$. The base grid state is then
$$
x_{\emptyset}
=
\{(0,0),(2,-1),(4,-2),(1,-3),(5,-4),(3,-5),(6,-6)\}.
$$

\begin{figure}[htp]
\centering
\includegraphics[width=\linewidth]{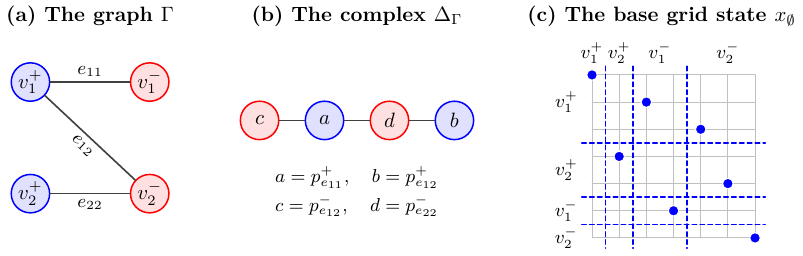}
\caption{In (c), dashed lines separate the groups. Three of the four $(v_i^+,v_j^-)$ blocks correspond to edges.}
\label{fig: minimal example, graph, simplical complex, planar grid}
\end{figure}
\end{example}

\subsection{Planar grid states for general simplices}
The block for $(i,j)$ is $[C_j,C_{j+1}-1]\times[1-R_{i+1},-R_i]$. It contains a coordinate of $\tau_\emptyset$ precisely when $A_{i,j}=1$, in which case the coordinate is $(C_j+v_{i,j},-(R_i+h_{i,j}))$ (Figure \ref{fig: minimal example, graph, simplical complex, planar grid}). The two poles of this edge specify a row transposition and a column transposition. We use these transpositions to assign a grid state to each simplex and show that deleting a pole gives an empty rectangle.

Write $\mathcal T(a,b)$ for the transposition interchanging the distinct labels $a$ and $b$ in $\{0,\ldots,s-1\}$. For the edge $e$ connecting $v_i^+\in V_+$ and $v^-_j\in V_-$, we write its poles as $p_{i,j}^{\pm}$. Define the associated adjacent transpositions
$$
	T_{i,j}^+ = \mathcal{T}{(R_i + h_{i,j} - 1,R_i + h_{i,j})}\text{ and } T_{i,j}^- = \mathcal{T}{(C_j + v_{i,j},C_j + v_{i,j}+1)}.
$$
Right composition swaps rows and left composition swaps columns. For a simplex $\sigma$, put the positive poles first and order each sign separately by increasing lexicographic order of $(i,j)$. Write
$$
	\sigma = [p^+_{i_1,j_1},\ldots,p^+_{i_m,j_m},p^-_{i_{m+1},j_{m+1}},
    \ldots,p^-_{i_n,j_n}].
$$
We then define
\begin{equation}\label{eq: grid state associated to simplex }
	\rho_\sigma^+ = T^+_{i_1,j_1} \circ \cdots \circ T^+_{i_m,j_m},~ \rho_\sigma^- = T^-_{i_{m+1},j_{m+1}} \circ \cdots \circ T^-_{i_n,j_n} \text{ and } \tau_{\sigma} = \rho^-_{\sigma}\circ \tau_{\emptyset}\circ \rho^+_{\sigma}.
\end{equation}

The crucial property of these grid states is that although they are formed from $\tau_{\emptyset}$ by pre- and post-composing with a set of transpositions, the block occupancy of any such grid state stays the same as that of $\tau_{\emptyset}$. Meanwhile, this observation produces a formula for the inversion number as well. More precisely, we have the following.

\begin{lemma}\label{lem: same block occupancy}
	For any simplex $\sigma$ of $\Delta_{\Gamma}$ and any pair $(a,b)$ such that $1\leq a,b \leq |V_+| + |V_-|$, we have
	\begin{equation}\label{eq: same block occupancy}
		\exists~k~s.t.~{\rm g}^R(k) = a \text{ and }{\rm g}^C(\tau_{\sigma}(k)) = b \Longleftrightarrow \exists~k~s.t.~{\rm g}^R(k) = a \text{ and }{\rm g}^C(\tau_{\emptyset}(k)) = b.
	\end{equation}
\end{lemma}
\begin{proof}
	We argue that each $T_{i,j}^+$ and $T_{i,j}^-$, for $A_{i,j} = 1$, does preserve blocks. For a pair $(i,j)$ with $A_{i,j}=1$, the adjacent transposition $T_{i,j}^+$ is used for pre-composition. Geometrically, the effect of $T_{i,j}^+$ is to swap two rows $y = -(R_i + h_{i,j}-1)$ and $y = -(R_i + h_{i,j})$. From \eqref{eq: h and v}, we know $1\leq h_{i,j}\leq {\rm deg}(v_i^+)$, and hence (cf. Definition \ref{defn: group index})
	\begin{equation}\label{eq: same row group}
		{\rm g}^R(R_i + h_{i,j} - 1) = {\rm g}^R(R_i + h_{i,j}) = i.
	\end{equation}
	Thus $T_{i,j}^+$ swaps two rows having the same row group index, and hence it preserves the block occupancies. Similar arguments hold for $T_{i,j}^-$: it swaps two columns with the same column group index, and hence preserves block occupancies.
\end{proof}

Suppose $\sigma_1=\sigma_2\cup\{p_{i,j}^{\varepsilon}\}$ with $p_{i,j}^{\varepsilon}\notin\sigma_2$. We treat the case $\varepsilon=+$. If $T_{i,j}^+$ is the rightmost factor of $\rho_{\sigma_1}^+$, then
$$
	\rho^-_{\sigma_1} = \rho^-_{\sigma_2}\text{ and }\rho^+_{\sigma_1} = \rho^+_{\sigma_2}\circ T_{i,j}^+ \Rightarrow \tau_{\sigma_1} = \tau_{\sigma_2}\circ T_{i,j}^+.
$$
The two states then differ by a thin rectangle. Its interior contains no state coordinates, so it contributes to the differential in the unmarked planar grid.

In general, we have
\begin{equation}\label{eq: differ by a general transposition}
	\rho^+_{\sigma_1} = P_1\circ T^+_{i,j}\circ P_2 \text{ and }\rho^{+}_{\sigma_2} = P_1\circ P_2 \Rightarrow \rho^+_{\sigma_1} = \rho^+_{\sigma_2} \circ (P_2^{-1}\circ T_{i,j}^+\circ P_2).
\end{equation}
The conjugate $P_2^{-1}\circ T_{i,j}^+\circ P_2$ is still a transposition. To see that the corresponding rectangle has no state coordinates in its interior, we use the \emph{inversion number}
\begin{equation}
	{\rm Ivt}(\tau) = \# \{(k_1,k_2)~|~0\leq k_1 < k_2 < s = |E| + |V|,~\tau(k_1) > \tau (k_2)\}.
\end{equation}
The following lemma is a standard fact.

\begin{lemma}[{\cite[Proposition 1.5.2 and Lemma 2.1.4]{bjorner2005combinatorics}}]\label{lem:inversion-transposition}
Suppose $\tau$ is an arbitrary permutation, and $\mathcal{T}(a,b)$ for $a < b$ is the transposition swapping $a$ and $b$. Then we have
$$
	{\rm Ivt}(\tau\circ \mathcal{T}(a,b)) - {\rm Ivt}(\tau) = \begin{cases}
		1 + 2N_{\tau}(a,b) &  \tau(a) < \tau(b)\\
		-1 - 2N_{\tau}(a,b) & \tau(a) > \tau(b)
	\end{cases}
$$
where
$$
	N_{\tau}(a,b) = \#\Bigr\{k~|~a<k<b,\ \min\{\tau(a),\tau(b)\}<\tau(k)<\max\{\tau(a),\tau(b)\}\Bigr\}.
$$
Similarly, we have
$$
	{\rm Ivt}(\mathcal{T}(a,b)\circ \tau) - {\rm Ivt}(\tau) = \begin{cases}
		1+2N_\tau^{\mathrm{L}}(a,b) & \tau^{-1}(a) < \tau^{-1}(b)\\
		-1-2N_\tau^{\mathrm{L}}(a,b) & \tau^{-1}(a) > \tau^{-1}(b)
\end{cases},
$$
where
$$
	N_\tau^{L}(a,b) = \#\Bigr\{ k~|~a<k<b, \min\{\tau^{-1}(a),\tau^{-1}(b)\} <\tau^{-1}(k) <\max\{\tau^{-1}(a),\tau^{-1}(b)\} \Bigr\}.
$$
\end{lemma}

The following formula makes every deletion a downward cover.

\begin{lemma}\label{lem: ivt formula for grid states}
	For any simplex $\sigma$ of $\Delta_{\Gamma}$, we have
	\begin{equation}\label{eq: inversion number formula}
		{\rm Ivt}(\tau_{\sigma}) = {\rm Ivt}(\tau_{\emptyset}) + |\sigma|.
	\end{equation}
\end{lemma}
\begin{proof}
	Assume that $\sigma$ has $n$ vertices, with $m$ positive ones $p^+_{i_1,j_1},\cdots p^+_{i_m,j_m}$ in their fixed ordering, and $n-m$ negative ones $p^-_{i_{m+1},j_{m+1}},\cdots p^-_{i_n,j_n}$.
	\begin{equation}\label{eq: decomposition into transpositions}
		\tau_{\sigma} = T^{-}_{i_{m+1},j_{m+1}}\circ\cdots\circ T^{-}_{i_n,j_n}\circ \tau_{\emptyset}\circ T^+_{i_{1},j_{1}}\circ\cdots\circ T^+_{i_{m},j_{m}}
	\end{equation}
	We pre-compose $T^+$ first and post-compose $T^-$ second. We first handle the positive part. Put $\tau_0^+=\tau_{\emptyset}$. For $1\leq \ell \leq m$, define
	$$
		\tau^+_{\ell} = \tau_{\emptyset}\circ T^+_{i_{1},j_{1}}\circ\cdots\circ T^+_{i_{\ell},j_{\ell}}
	$$
	We use induction to prove the following three things, interpreting (I2) at $\ell=0$ as the inequality for every pair $(i,j)$ with $A_{i,j}=1$:
	\begin{itemize}
		\item [(I1)] We have ${\rm Ivt}(\tau_\ell^+)={\rm Ivt}(\tau_{\emptyset})+\ell$.
		\item [(I2)] In the lexicographic order of pairs $(i,j)$, for any $(i,j) > (i_{\ell},j_{\ell})$ such that $A_{i,j} = 1$, we have
		$$
			{\rm g}^C(\tau_\ell^+(R_i + h_{i,j} - 1)) < {\rm g}^C(\tau_\ell^+(R_i + h_{i,j}))
		$$
		\item [(I3)] For any pair $(i,j)$ such that $A_{i,j} = 1$, we have
		$$
			{\rm g}^R((\tau_\ell^+)^{-1}(C_j + v_{i,j})) < {\rm g}^R((\tau_\ell^+)^{-1}(C_j + v_{i,j} + 1))
		$$
	\end{itemize}
	The base case $\tau_{\emptyset}$ follows from Lemma \ref{lem: grid points of tau_emptyset are well positioned}. Now assume (I1), (I2), and (I3) hold for $\ell$. We establish them for $\ell + 1$.
	
	Recall that in the definition of $\tau_{\sigma}$ in \eqref{eq: grid state associated to simplex }, the vertices, or poles, are ordered in the lexicographic order of the indices $(i,j)$. For $\ell\geq1$, we have $(i_{\ell+1},j_{\ell+1}) > (i_{\ell},j_{\ell})$; for $\ell=0$, the base case of (I2) applies to every edge pair. Then (I2) and Lemma \ref{lem:inversion-transposition} directly imply that
	$$
		{\rm Ivt}(\tau_{\ell+1}^+) = {\rm Ivt}(\tau_{\ell}^+\circ T^+_{i_{\ell+1},j_{\ell+1}}) = {\rm Ivt}(\tau_{\ell}^+) + 1.
	$$
	So (I1) holds for $\ell+1$. For (I3), since $T^+_{i_{\ell+1},j_{\ell+1}}$ swaps rows within a single row group, we have, for every column index $c$,
	$$
		{\rm g}^R((\tau_{\ell+1}^+)^{-1}(c))
		={\rm g}^R(T^+_{i_{\ell+1},j_{\ell+1}}((\tau_\ell^+)^{-1}(c)))
		={\rm g}^R((\tau_\ell^+)^{-1}(c)).
	$$
	Thus (I3) is preserved.
	
	For (I2), assume $(i,j) > (i_{\ell+1},j_{\ell+1})$. There are several situations.
	
	\noindent{\bf Case 1}. $i > i_{\ell+1}$. Since $T^+_{i_{\ell+1},j_{\ell+1}}$ only swaps two rows in group $i_{\ell+1}$, Equation \ref{eq: same row group} then implies that
	$$
		{\rm g}^C(\tau_{\ell+1}^+(R_i + h_{i,j} - 1)) = {\rm g}^C(\tau_\ell^+(R_i + h_{i,j} - 1)) < {\rm g}^C(\tau_\ell^+(R_i + h_{i,j})) = {\rm g}^C(\tau_{\ell+1}^+(R_i + h_{i,j}))
	$$
	
	\noindent{\bf Case 2}. $i = i_{\ell+1}$ and $j > j_{\ell + 1}$. A basic observation is that
	$$
		R_i + h_{i,j} > R_{i_{\ell+1}} + h_{i_{\ell+1},j_{\ell+1}}.
	$$
	If $R_i + h_{i,j} - 1 > R_{i_{\ell+1}} + h_{i_{\ell+1},j_{\ell+1}}$, then the swap from $T^+_{i_{\ell+1},j_{\ell+1}}$ is irrelevant, and, as in Case 1, we have
	$$
		{\rm g}^C(\tau_{\ell+1}^+(R_i + h_{i,j} - 1)) = {\rm g}^C(\tau_\ell^+(R_i + h_{i,j} - 1)) < {\rm g}^C(\tau_\ell^+(R_i + h_{i,j})) = {\rm g}^C(\tau_{\ell+1}^+(R_i + h_{i,j})).
	$$
	If we have $R_i + h_{i,j} - 1 = R_{i_{\ell+1}} + h_{i_{\ell+1},j_{\ell+1}}$, then we have
	$$
		\begin{aligned}
			{\rm g}^C(\tau_{\ell+1}^+(R_i + h_{i,j} - 1)) &= {\rm g}^C(\tau_{\ell}^+(R_{i_{\ell + 1}} + h_{i_{\ell + 1},j_{\ell + 1}} - 1))\\
			\text{(inductive hypothesis (I2))}~&< {\rm g}^C(\tau_{\ell}^+(R_{i_{\ell + 1}} + h_{i_{\ell + 1},j_{\ell + 1}}))\\
			&= {\rm g}^C(\tau_{\ell}^+(R_{i} + h_{i,j} - 1))\\
			&< {\rm g}^C(\tau_{\ell}^+(R_{i} + h_{i,j}))\\
			(T^+_{i_{\ell+1},j_{\ell+1}} \text{ does not touch }~R_{i} + h_{i,j})&= {\rm g}^C(\tau_{\ell+1}^+(R_{i} + h_{i,j}))
		\end{aligned}
	$$
	This verifies (I2) for $(\ell + 1)$ and completes the proof for the positive part. One can conduct a second induction for the negative part with a similar argument to conclude the proof, which we will omit here. The starting point is the inequalities of (I3) that are shown to be preserved through the inductive argument for the positive part.
\end{proof}

\begin{corollary}
	Suppose $\sigma\neq \sigma'$ are two distinct simplex in $\Delta_{\Gamma}$. Then $\tau_{\sigma}\neq \tau_{\sigma'}$.
\end{corollary}
\begin{proof}
	Lemma \ref{lem: ivt formula for grid states} implies that $\tau_{\sigma}= \tau_{\sigma'}$ only when $|\sigma| = |\sigma'|$. We hence conduction an induction on size of the set of vertices. Size $0$ is trivial: there is only empty simplex. Now assume that any two distinct simplex of $\Delta_{\Gamma}$ of size $n-1$ must have distinct grid states. We work on two simplexes $\sigma$ and $\sigma'$ of size $n$. As in \eqref{eq: decomposition into transpositions}, we order the set of vertices and obtain decompositions
	$$
		\begin{aligned}
			\tau_{\sigma} &= T^{-}_{i_{m+1},j_{m+1}}\circ\cdots\circ T^{-}_{i_n,j_n}\circ \tau_{\emptyset}\circ T^+_{i_{1},j_{1}}\circ\cdots\circ T^+_{i_{m},j_{m}}\\
			\tau_{\sigma'} &= T^{-}_{i'_{m'+1},j'_{m'+1}}\circ\cdots\circ T^{-}_{i'_n,j'_n}\circ \tau_{\emptyset}\circ T^+_{i'_{1},j'_{1}}\circ\cdots\circ T^+_{i'_{m'},j'_{m'}}
		\end{aligned}
	$$
	We work on the case $m > 0$. If $m = 0$, similar argument apply to $T^-_{i_1,j_1}$. So from the proof of Lemma \ref{lem: ivt formula for grid states}, we can actually characterize the pair $(i_m,j_m)$:
	$$
		{\rm g}^C(\tau_{\sigma}(R_{i_m} + h_{i_m,j_m})) < {\rm g}^C(\tau_{\emptyset}(R_{i_m} + h_{i_m,j_m}))
	$$ 
	and for any $(i,j) > (i_m,j_m)$ in the lexicographic order with $A_{i,j} = 1$, we have
	$$
		{\rm g}^C(\tau_{\sigma}(R_i + h_{i,j})) = {\rm g}^C(\tau_{\emptyset}(R_i + h_{i,j})).
	$$
	So if $\tau_{\sigma}= \tau_{\sigma'}$, this forces $m'>0$ and $(i_m,j_m) = (i'_{m'},j'_{m'})$, and hence
	$$
		\tau_{\sigma\backslash \{p_{i_m,j_m}^+\}} = \tau_{\sigma'\backslash \{p_{i_m,j_m}^+\}}
	$$
	Yet the new pair has size $(n-1)$. Hence we conclude $\sigma\backslash \{p_{i_m,j_m}^+\} = \sigma'\backslash \{p_{i_m,j_m}^+\}$ and hence $\sigma = \sigma'$ and we complete the induction.
\end{proof}

\begin{corollary}\label{cor: simplicial differential correspond to empty rectangle}
	Suppose $\sigma_1$ and $\sigma_2$ are two simplices of $\Delta_{\Gamma}$ such that $\sigma_2 = \sigma_1 \backslash \{p^{\epsilon}_e\}$ for some pole $p_e^\epsilon\in\sigma_1$. Then the two grid states $\tau_{\sigma_1}$ and $\tau_{\sigma_2}$ have $(s-2)$ overlapping points. Moreover, the four remaining distinct points from $\tau_{\sigma_1}$ and $\tau_{\sigma_2}$ are the four corners of a planar rectangle $R$ such that the following hold:
	\begin{enumerate}
		\item The northeast and southwest corners of $R$ belong to $\tau_{\sigma_1}$ and the other two belong to $\tau_{\sigma_2}$.
		\item $R$ is empty, i.e., the interior of the rectangle contains no points from either $\tau_{\sigma_1}$ or $\tau_{\sigma_2}$.
	\end{enumerate}
\end{corollary}
\begin{proof}
We prove the corollary in the case $\epsilon = +$. The argument for the other case is similar. Assume $e$ connects $v^+_i\in V_+$ and $v_j^-\in V_-$. Then, as in \eqref{eq: grid state associated to simplex } and \eqref{eq: differ by a general transposition}, we can write
$$
\tau_{\sigma_1} = \tau_{\sigma_2} \circ (P_2^{-1}\circ T_{i,j}^+\circ P_2),
$$
where we have decompositions
$$
\tau_{\sigma_1} = \rho_{\sigma_2}^-\circ \tau_{\emptyset}\circ P_1\circ T_{i,j}^+\circ P_2\text{ and }\tau_{\sigma_2} = \rho_{\sigma_2}^-\circ \tau_{\emptyset}\circ P_1\circ P_2.
$$
Since $T_{i,j}^+$ is a transposition, so is its conjugate. As a result, we can write
$$
	P_2^{-1}\circ T_{i,j}^+\circ P_2 = \mathcal{T}(a,b)
$$
for some $a<b$. Hence, $\tau_{\sigma_1}$ and $\tau_{\sigma_2}$ only differ at two points of each, and the four points form the vertices of a rectangle $R$. Applying Lemma \ref{lem: ivt formula for grid states}, we know
$$
{\rm Ivt}(\tau_{\sigma_2}\circ \mathcal{T}(a,b)) - {\rm Ivt}(\tau_{\sigma_2}) = 1,
$$
and hence Lemma \ref{lem:inversion-transposition} implies that
$$
\tau_{\sigma_2}(a) < \tau_{\sigma_2}(b)\text{ and } N_{\tau_{\sigma_2}}(a,b) = 0.
$$
The inequality $\tau_{\sigma_2}(a) < \tau_{\sigma_2}(b)$ is equivalent to (1) and the equality $N_{\tau_{\sigma_2}}(a,b) = 0$ is equivalent to (2).
\end{proof}

\subsection{Choice of marks on the planar grid diagram}
Corollary \ref{cor: simplicial differential correspond to empty rectangle} gives an empty rectangle for each face deletion in the unmarked planar grid. To obtain a direct summand, we must keep these rectangles and block every other rectangle entering or leaving the set
\begin{equation}\label{eq: definition of S_Gamma}
	\mathcal{S}_{\Gamma} = \{\tau_{\sigma}~|~\sigma\text{ is a simplex of }\Delta_{\Gamma}\}.
\end{equation}
\begin{definition}\label{defn: mark}
	A {\it square} on the planar grid $\mathcal{G}_p$ is a component of the complement of the grid lines inside $[0,s-1]\times[1-s,0]$. A {\it mark} is a point whose coordinates are both half integers, i.e., a point at the center of some square.
\end{definition}
We will establish the following proposition.
\begin{prop}\label{prop: existence of suitable marks}\label{lem:closure-planar-input}
	There exists a set of marks $\mathfrak{M}$ on the planar grid diagram $\mathcal{G}_p$, such that for any two grid states $x_1$ and $x_2$, if there exists an empty unblocked rectangle from $x_1$ to $x_2$, then either $x_i\in\mathcal{S}_{\Gamma}$ for $i=1,2$ or $x_i\not\in\mathcal{S}_{\Gamma}$ for $i=1,2$.

	Furthermore, if $x_i\in\mathcal{S}_{\Gamma}$ for $i=1,2$, and we write $x_i = \tau_{\sigma_i}$ as in \eqref{eq: grid state associated to simplex }, then there is an empty unblocked rectangle from $x_1$ to $x_2$ if and only if $\sigma_2$ is obtained from $\sigma_1$ by removing a vertex.
\end{prop}

In order to prove the above proposition, we first make some preparations.
\begin{definition}\label{defn: northwest rank}
	For a pair of integers $r,c$ and a permutation $\tau$, define the {\it northwest rank} to be
	$$
		R^{NW}_{r,c}(\tau) = \# \{k\in\{0,\ldots,s-1\}~|~k\leq r,~\tau(k)\leq c\}.
	$$
	For $0\leq r,c\leq s-1$, this counts the number of points of $\tau$ inside the rectangular region whose northwest corner is $(0,0)$ and whose southeast corner is $(c,-r)$.
\end{definition}

\begin{figure}[ht]
\centering
\includegraphics{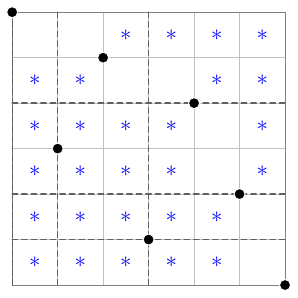}
\caption{Stars denote $\mathfrak M$, black points $\tau_\emptyset$, and dashed lines the last grid lines of the groups.}
\label{fig: canonical marks on minimal grid}
\end{figure}

We now define the marks we will use to establish Proposition \ref{prop: existence of suitable marks}:
\begin{equation}\label{eq: definition of set of marks}
	\mathfrak{M} = \{(c + \frac{1}{2},-r-\frac{1}{2})~|~0\leq r,c\leq s-2,~\forall\sigma\text{ in }\Delta_{\Gamma},~R^{NW}_{r,c}(\tau_{\sigma}) = R^{NW}_{r,c}(\tau_{\emptyset})\}.
\end{equation}
See Figure \ref{fig: canonical marks on minimal grid} for an example.

\begin{remark}
	The construction marks every square at which the northwest rank is constant on the states in $\mathcal S_\Gamma$. A smaller set of marks may suffice to block all unwanted rectangles incident to these states.
\end{remark}

\begin{lemma}\label{lem: difference of northwest rank}
	Suppose $x_1$ and $x_2$ are two grid states of $\mathcal{G}_p$ and there exists a rectangle $R$ from $x_1$ to $x_2$. Viewing $R$ as a region in the planar grid, we have, for any $0\leq r,c\leq s-2$,
	$$
		R^{NW}_{r,c}(x_2) - R^{NW}_{r,c}(x_1) = \begin{cases}
			0 & (c + \frac{1}{2},-r - \frac{1}{2}) \not\in R\\
			1 & (c + \frac{1}{2},-r - \frac{1}{2}) \in R
		\end{cases}
	$$
\end{lemma}
\begin{proof}
	The points away from the four corners contribute equally to both ranks. If the row cut separates the two rows and the column cut separates the two columns, the northwest prefix gains exactly the northwest corner. Otherwise it has the same number of corners in both states.
\end{proof}

\begin{lemma}\label{lem: new interpretation of S_Gamma}
	Let $\mathcal{S}_{\Gamma}$ be defined as in \eqref{eq: definition of S_Gamma}. Write
	\begin{equation}\label{eq: canonical marked rank characterization}
		\mathcal{S}'_\Gamma =\left\{ \tau~ \middle|~\forall(c+\frac{1}{2},-r-\frac{1}{2})\in\mathfrak{M},~R^{NW}_{r,c}(\tau) = R^{NW}_{r,c}(\tau_\emptyset) \right\}.
\end{equation}
Then we have $\mathcal{S}_{\Gamma} = \mathcal{S}'_{\Gamma}$.
\end{lemma}
\begin{proof}
	A first observation is that $\mathcal{S}_{\Gamma} \subset \mathcal{S}'_{\Gamma}$ by the construction of $\mathfrak{M}$ in \eqref{eq: definition of set of marks}. We now argue that no more grid states can be included. More precisely, assume $\tau \in \mathcal{S}'_{\Gamma}$. We will show that there exists a simplex $\sigma$ in $\Delta_{\Gamma}$ such that $\tau = \tau_{\sigma}$.

	\noindent{\bf Claim 1}. The block occupancies (cf. Definition \ref{defn: group index}) of $\tau$ and $\tau_{\emptyset}$ agree, i.e.,
	$$
		\exists~k~s.t.~{\rm g}^R(k) = r \text{ and }{\rm g}^C(\tau(k)) = c \Longleftrightarrow \exists~k~s.t.~{\rm g}^R(k) = r \text{ and }{\rm g}^C(\tau_{\emptyset}(k)) = c.
	$$
	Indeed, the rectangle northwest of the southeast corner of a block is a union of blocks. The $s$ occupied blocks of $\tau_\emptyset$ remain occupied in every $\tau_\sigma$ by Lemma \ref{lem: same block occupancy}. Each therefore contains exactly one of its $s$ points. It follows that the rank at this corner is the same for all $\tau_\sigma$. At an interior cut the corresponding square is therefore marked. At the outer cuts the equality holds for every permutation, since
	$$
	R^{NW}_{s-1,c}=c+1,\qquad R^{NW}_{r,s-1}=r+1
	$$
	for $0\leq r,c\leq s-1$, and a cut at index $-1$ has rank zero. Thus $\tau$ and $\tau_\emptyset$ have the same ranks at all group boundaries. Taking successive differences in both indices gives the number of points in each block. These numbers agree and are at most one by Lemma \ref{lem: grid point distribution}. See Figure \ref{fig: northwest rank and block occupancy}.

\begin{figure}[ht]
\centering
\includegraphics{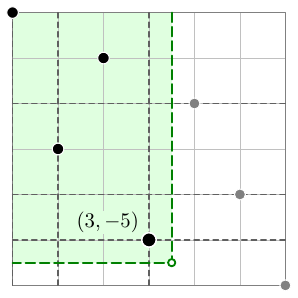}
\caption{The four points in the shaded region give $R^{NW}_{5,3}(\tau_\emptyset)=4$.}
\label{fig: northwest rank and block occupancy}
\end{figure}

\noindent{\bf Claim 2}. Fix any $(i,j)$ such that $A_{i,j} = 1$. Suppose $(c^{\emptyset}_{i,j} = C_j + v_{i,j}, -r^{\emptyset}_{i,j} = -(R_i + h_{i,j}))$ is the unique point of $\tau_{\emptyset}$ in the block with row group index $i$ and column group index $|V_+| + j$, as specified by Lemma \ref{lem: grid point distribution} and \eqref{eq: base permutation}. Let $(c_{i,j},-r_{i,j})$ be the unique point of $\tau$ in the same block guaranteed by Claim 1. Then
\begin{equation}\label{eq: potential positions for points of tau}
	c_{i,j} - c^{\emptyset}_{i,j} \leq 1,~r^{\emptyset}_{i,j} - r_{i,j} \leq 1, \text{ and } (c_{i,j} - c^{\emptyset}_{i,j}, r^{\emptyset}_{i,j} - r_{i,j})\neq (1,1).
\end{equation}

For the face states $\tau_\sigma$ the proof of injectivity above already gives both displacement bounds. Attaining both upper bounds would select both poles of one edge. We now establish the same restrictions using only the marked ranks and Claim 1.

We first prove the two one-sided bounds in \eqref{eq: potential positions for points of tau}.

First observe that when $h_{i,j}=1$, then the unique occupancy from Claim 1 already implies $r^{\emptyset}_{i,j} - r_{i,j} \leq 1$. For the remaining case of the row bound, suppose $h_{i,j}\geq2$. Take $r=R_i+h_{i,j}-2 \text{ and } c=C_j-1$. See Figure \ref{fig: northwest rank row control} for an illustration.

\begin{figure}[ht]
\centering
\includegraphics{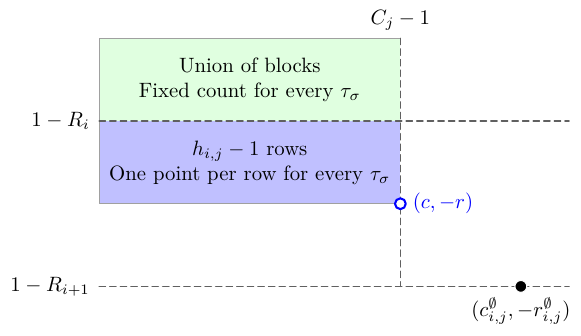}
\caption{Green marks the fixed contribution from row groups preceding $i$.}
\label{fig: northwest rank row control}
\end{figure}

We first show that for any simplex $\sigma$ of $\Delta_{\Gamma}$, we have $R^{NW}_{r,c}(\tau_{\sigma}) = R^{NW}_{r,c}(\tau_{\emptyset})$.
All planar regions in the remainder of this proof are understood to be intersected with $\mathcal G_p$. The first observation is that we can divide the northwest region of $(c,-r)$ into two parts $[0,c]\times[1-R_i,0]\cup [0,c]\times[-r,1-R_i)$. The first part $[0,c]\times[1-R_i,0]$ is a union of blocks, so the number of points from $\tau_{\sigma}$ inside coincides with that of $\tau_{\emptyset}$ by Lemma \ref{lem: same block occupancy}. So we focus on the second part $[0,c]\times[-r,1-R_i)$. We argue that there are precisely $(h_{i,j} - 1)$ points for all $\sigma$ (i.e., each row contains one point). The explicit definition of $\tau_{\emptyset}$ in \eqref{eq: base permutation} implies that there are precisely $h_{i,j}-1$ many points of $\tau_{\emptyset}$ inside this region. For a face state, the point of any edge $(i,j')$ with $j'\geq j$ starts in row $R_i+h_{i,j'}\geq r+2$ and moves up by at most one. The point in the singleton column and the points of the edges $(i,j')$ with $j'<j$ stay to the left of column $C_j$, since the column transpositions preserve column groups. Thus all $h_{i,j}-1$ rows of the second region contribute a point.

Now since $R^{NW}_{r,c}(\tau_{\sigma}) = R^{NW}_{r,c}(\tau_{\emptyset})$ for all $\sigma$, we know that
$$
	(c+\frac{1}{2}, -r -\frac{1}{2}) \in \mathfrak{M} \Rightarrow R^{NW}_{r,c}(\tau) = R^{NW}_{r,c}(\tau_{\emptyset}).
$$
Now the point count of $\tau$ inside the region $[0,c]\times[1-R_i,0]$ coincides with that of $\tau_{\emptyset}$ by Claim 1, and hence the point count of $\tau$ inside the region $[0,c]\times[-r,1-R_i)$ also coincides with that of $\tau_{\emptyset}$, i.e., $h_{i,j} - 1$. This means that each row from $-R_i$ to $-r$ already contains one point of $\tau$ with column index $c' \leq c$. In particular, we conclude that
$$
	r_{i,j} \geq r + 1 = R_i + h_{i,j} - 1 = r^{\emptyset}_{i,j} - 1
$$
which is the desired row bound.

For the column bound, for every edge $(i,j)$ including those with $h_{i,j}=1$, use the cut at $r=R_{i+1}-1$, $c=c^\emptyset_{i,j}+1$. In rows through group $i$, the column group beginning at $C_j$ contains $v_{i,j}+1$ points. In the base state they occupy $C_j,\ldots,c^\emptyset_{i,j}$. Each moves right by at most one in a face state, so all are counted at this cut. The contribution from earlier column groups is fixed by block occupancy. Thus the rank at the cut is fixed for every face state and hence for $\tau$ (automatically if $c=s-1$). By Claim 1 there are still exactly $v_{i,j}+1$ such points, so each, including the point of $(i,j)$, lies at or to the left of $c^\emptyset_{i,j}+1$.

It remains to show that $(c_{i,j} - c^{\emptyset}_{i,j}, r^{\emptyset}_{i,j} - r_{i,j})\neq (1,1)$. We adopt a similar argument: take $r=r^\emptyset_{i,j}-1$ and $c=c^\emptyset_{i,j}$. We first show that the northwest rank count with respect to $(r,c)$ is the same for all $\tau_{\sigma}$ and then use it to derive the desired result for $\tau$. To do this, define
$$
	\alpha(\tau) = \begin{cases}
		1 & r_{i,j} = r^{\emptyset}_{i,j} - 1\\
		0 & \text{otherwise}
	\end{cases}\text{ and }\beta(\tau) = \begin{cases}
		1 & c_{i,j} = c^{\emptyset}_{i,j} + 1\\
		0 & \text{otherwise}
	\end{cases}.
$$
See Figure \ref{fig: northwest-rank-last-case} for an illustration.

\begin{figure}[ht]
\centering
\includegraphics{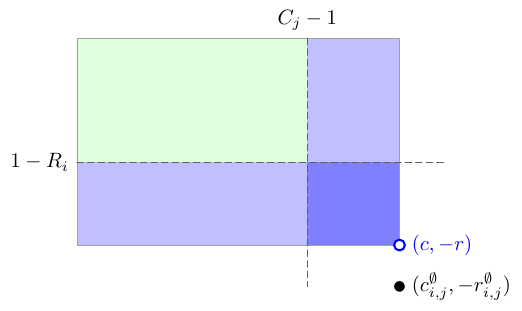}
\caption{Only the blue L-shaped region enters the rank comparison.}
\label{fig: northwest-rank-last-case}
\end{figure}

To compute $R^{NW}_{r,c}(\tau) - R^{NW}_{r,c}(\tau_{\emptyset})$, we make a decomposition:
$$
\begin{aligned}
	\lbrack 0,c\rbrack\times [-r,0] &= [0, C_j - 1]\times [1 - R_i,0] \cup [0, C_j - 1]\times [-r,1 - R_i) \\
	&\cup (C_j - 1,c]\times [1 - R_i, 0] \cup (C_j - 1, c] \times [-r, 1 - R_i).
\end{aligned}
$$
We count the contributions to $R^{NW}_{r,c}(\tau)$ from these four regions separately.
\begin{itemize}
	\item The first region $[0, C_j - 1]\times [1 - R_i,0]$ is a union of blocks, so it contributes $0$ to $R^{NW}_{r,c}(\tau) - R^{NW}_{r,c}(\tau_{\emptyset})$ by Claim 1.
	\item The second region $[0, C_j - 1]\times [-r,1 - R_i)$ contains $h_{i,j}$ rows of group $i$. By the row bound, every edge point $(i,j')$ with $j'>j$ lies below these rows. Thus each row contributes a point to the left of $C_j$, except when the point of $(i,j)$ is in row $r$. The contribution is $h_{i,j}-\alpha(\tau)$ for $\tau$ and $h_{i,j}$ for $\tau_\emptyset$.
	\item On the third region $(C_j - 1,c]\times [1 - R_i, 0]$, there are $v_{i,j}$ many points of $\tau_{\emptyset}$. Each of them has column index $c' < c_{i,j}^{\emptyset}$. Above we have already shown that each corresponding point of $\tau$ can have its column index increased by at most 1, and these points cannot be swapped into blocks of smaller column groups, so this region contributes $0$ to $R^{NW}_{r,c}(\tau) - R^{NW}_{r,c}(\tau_{\emptyset})$.
	\item On the fourth region $(C_j - 1, c] \times [-r, 1 - R_i)$, note that we have already concluded that $r_{i,j} \geq r$. As a result, we know that this region contributes $1$ to $R^{NW}_{r,c}(\tau) - R^{NW}_{r,c}(\tau_{\emptyset})$ precisely when $\alpha(\tau) = 1$ and $\beta(\tau) = 0$.
\end{itemize}
In summary, we conclude that
\begin{equation}\label{eq: R_(r_i,j + 1, c_i,j)}
	R^{NW}_{r,c}(\tau) - R^{NW}_{r,c}(\tau_{\emptyset}) = -\alpha(\tau)\cdot \beta(\tau).
\end{equation}
Now note that Equation \ref{eq: R_(r_i,j + 1, c_i,j)} holds for all $\tau_{\sigma}$. Since the construction of $\Delta_{\Gamma}$ excludes both poles of a single edge from occurring in a simplex, we conclude that
$$
	\begin{aligned}
		\alpha(\tau_{\sigma})\cdot \beta(\tau_{\sigma}) = 0 ~\forall \sigma &\Rightarrow R^{NW}_{r,c}(\tau_{\sigma}) = R^{NW}_{r,c}(\tau_{\emptyset}) ~\forall \sigma\\
		&\Rightarrow (c + \frac{1}{2}, - r - \frac{1}{2})\in \mathfrak{M}\\
		&\Rightarrow R^{NW}_{r,c}(\tau) = R^{NW}_{r,c}(\tau_{\emptyset})\\
		&\Rightarrow \alpha(\tau)\cdot \beta(\tau) = 0\\
		&\Rightarrow (c_{i,j} - c^{\emptyset}_{i,j}, r^{\emptyset}_{i,j} - r_{i,j})\neq (1,1)
	\end{aligned}
$$
Hence we conclude the proof of Claim 2.

\noindent{\bf Claim 3}. Suppose $\tau$ is a grid state that satisfies the conclusions of Claim 1 and Claim 2 (so not necessarily in $\mathcal{S}'_{\Gamma}$). Let
$$
	\sigma^+ = \{p_{i,j}^+~|~r_{i,j}  = r^{\emptyset}_{i,j} - 1\} \text{ and } \sigma^- = \{p_{i,j}^-~|~c_{i,j}  = c^{\emptyset}_{i,j} + 1\}
$$
Here $(c_{i,j},-r_{i,j})$ is the point of $\tau$ defined as in Claim 2. Then
$$
\tau=\rho^-_{\sigma^-}\circ\tau_{\emptyset}\circ\rho^+_{\sigma^+},
$$
where $\rho^\pm_{\sigma^\pm}$ are the ordered products of adjacent transpositions specified in \eqref{eq: grid state associated to simplex }, formed for the pole sets $\sigma^\pm$. Claim 4 will establish that their union is a simplex.

We start with the assumption that $\sigma^-\neq\emptyset$. We then work with the smallest $(i,j)$ such that $c_{i,j}  = c^{\emptyset}_{i,j} + 1$. Let $\tau' = T_{i,j}^-\circ\tau$. We show that $\tau'$ satisfies the conclusions of Claim 1 and Claim 2 as well. Claim 1 follows immediately from the proof of Lemma \ref{lem: same block occupancy}. Let $r = \tau^{-1}(c_{i,j}^{\emptyset})$. Then $(c_{i,j}^{\emptyset},-r)$ is a point of $\tau$. By construction, $T_{i,j}^-$ swaps two columns $c^{\emptyset}_{i,j}$ and $c^{\emptyset}_{i,j} + 1$, so the two points of $\tau'$ that differ from those of $\tau$ are
$$
	(c^{\emptyset}_{i,j}, -r_{i,j})\text{ and } (c_{i,j} = c^{\emptyset}_{i,j} + 1, -r).
$$
The former point satisfies Claim 2 automatically, and so we focus on the second point. When ${\rm g}^R(r) > |V_+|$, then Claim 2 holds vacuously. Now assume ${\rm g}^R(r) = i' \leq |V_+|$. By Claim 1, we have $A_{i',j} = 1$ and $r = r_{i',j}$. Note that before the column swap, we have $c_{i',j} = c^{\emptyset}_{i,j}$.

If $i' < i$, then the minimality of $(i,j)$ and Claim 2 imply that
$$
	c_{i',j} \leq c^{\emptyset}_{i',j} < c^{\emptyset}_{i,j} = c_{i',j},
$$
which is absurd. As a result, we must have $i' > i$ and hence
$$
	c'_{i',j} = c^{\emptyset}_{i,j} + 1 \leq c^{\emptyset}_{i',j},
$$
where $c'_{i',j}$ denotes the column index of the point of $\tau'$ in the block corresponding to $(i',j)$. Thus Claim 2 is established.

Now note $c'_{i,j} = c^{\emptyset}_{i,j}$, so the new minimality of $(i,j)$ for $\tau'$ increases. Applying this argument repeatedly, we arrive at the situation when $\sigma^- = \emptyset$. When $\sigma^+\neq \emptyset$, we conduct a similar argument using $T^+_{i,j}$ for the maximal $(i,j)$ such that $r_{i,j} = r^{\emptyset}_{i,j} - 1$. The final result is a permutation $\tau''$ such that
$$
	c''_{i,j} \leq c^{\emptyset}_{i,j}\text{ and }r''_{i,j} \geq r^{\emptyset}_{i,j} \text{ for all }(i,j)~\text{such that }A_{i,j} = 1,
$$
which satisfies Claim 1 as well. Then it is straightforward to show that $\tau'' = \tau_{\emptyset}$. Hence Claim 3 is proved.

\noindent{\bf Claim 4}. Suppose $\tau\in \mathcal{S}'_{\Gamma}$. Let $\sigma^+$ and $\sigma^-$ be defined as in Claim 3. Then the simplex $\sigma = \sigma^+\cup \sigma^-$ is a simplex of $\Delta_{\Gamma}$.

To show Claim 4, note that Claim 2 has already excluded the possibility that the two poles of the same edge $e$ coexist in $\sigma$. It remains to show that for any $v_i^+\in V_+$, we have
$$
	F^+_i = \{p^+_{i,j}~|~A_{i,j} = 1\}\not\subseteq \sigma,
$$
and that $F^-_j\not\subseteq \sigma$ for every $v_j^-\in V_-$. We show that $F_1^+\not\subseteq \sigma$ and all the remaining cases follow similarly. Assume the contrary, i.e., $F_1^+\subseteq \sigma$. Then each $T_{1,j}^+$ is applied in $\tau = \tau_{\sigma}$ and hence $r_{1,j} = R_1 + h_{1,j} - 1$ for all $j$ such that $A_{1,j} = 1$. The row group corresponding to $i = 1$ has ${\rm deg}(v^+_1) + 1$ rows, and the above values $r_{1,j}$ occupy ${\rm deg}(v^+_1)$ of them. Together with Claim 1, this forces a point $(0, 1 - R_2)$ of $\tau$ to lie on the bottom row of row group $1$.

To derive a contradiction, observe that for every simplex $\sigma'$ of $\Delta_{\Gamma}$, the point $(0, 1 - R_2)$ cannot belong to $\tau_{\sigma'}$ since $F^+_{1}\not\subseteq \sigma'$. To obstruct this, write $r = R_2 -2$ and $c = 0$. It is then straightforward to check that
$$
	R^{NW}_{r,c}(\tau_{\sigma'}) = R^{NW}_{r,c}(\tau_{\emptyset})\text{ while }R^{NW}_{r,c}(\tau) = R^{NW}_{r,c}(\tau_{\emptyset}) - 1.
$$
Hence this contradicts the fact that $\tau\in \mathcal{S}'_{\Gamma}$.
 
Claims 3 and 4, together with \eqref{eq: grid state associated to simplex }, complete the proof of the lemma.
\end{proof}

\begin{proof}[Proof of Proposition \ref{prop: existence of suitable marks}]
Let $\mathfrak{M}$ be just the set of marks in \eqref{eq: definition of set of marks}. We have already shown that there is an identification $\mathcal{S}_{\Gamma} = \mathcal{S}'_{\Gamma}$ as in Lemma \ref{lem: new interpretation of S_Gamma}, one defined via simplices and one defined via northwest ranks associated to the marks.

For two grid states $x_1$ and $x_2$, if there exists an empty rectangle $R$ from $x_1$ to $x_2$ avoiding all marks in $\mathfrak{M}$, and either $x_1$ or $x_2$ is in $\mathcal{S}_{\Gamma}$, then Lemma \ref{lem: difference of northwest rank} and Lemma \ref{lem: new interpretation of S_Gamma} force the other to be in $\mathcal{S}_{\Gamma}$ as well.

For each face deletion, Corollary \ref{cor: simplicial differential correspond to empty rectangle} gives an empty rectangle. Its endpoints have equal ranks at every mark, so Lemma \ref{lem: difference of northwest rank} shows that it is unblocked.

It remains to show that, for two simplices $\sigma_1$ and $\sigma_2$ of $\Delta_{\Gamma}$, if there is an empty rectangle from $\tau_{\sigma_1}$ to $\tau_{\sigma_2}$ containing no marks, then $\sigma_2 = \sigma_1 \backslash \{p_e^{\varepsilon}\}$ for some pole $p_{e}^{\varepsilon}$.

The first observation is that by Lemmas \ref{lem:inversion-transposition} and \ref{lem: ivt formula for grid states}, we do have
$$
	|\sigma_1| = |\sigma_2| + 1.
$$
So it suffices to show that $\sigma_2\subseteq\sigma_1$. Now, let the four vertices of the rectangle have the coordinates
$$
	NW = (c_1, -r_1),~NE = (c_2, -r_1),~SW = (c_1, -r_2),\text{ and }SE = (c_2, -r_2).
$$
We first observe that either ${\rm g}^R(r_1) = {\rm g}^R(r_2)$ or ${\rm g}^C(c_1) = {\rm g}^C(c_2)$. Or else, the swap will change the block occupancy in Lemma \ref{lem: same block occupancy}. Also, we cannot have ${\rm g}^R(r_1) = {\rm g}^R(r_2)$ and ${\rm g}^C(c_1) = {\rm g}^C(c_2)$, since the block would contain two points, contrary to Lemmas \ref{lem: grid point distribution} and \ref{lem: same block occupancy}. As a result, either the row group indices are equal or the column group indices are equal. The two situations are similar, so we focus on the case ${\rm g}^R(r_1) = {\rm g}^R(r_2)$.

By Claims 2 and 3 in the proof of Lemma \ref{lem: new interpretation of S_Gamma}, an edge point carries its positive pole precisely in row $r^\emptyset_{i,j}-1$, its smallest possible row index. In the same row group, the swap preserves the columns and hence every negative pole. The point at $SW$ moves up and can only gain a positive pole. The point at $NE$ moves down and can only lose one. A point in a singleton column carries no pole. Since the cardinality drops by one, one pole is lost and none is gained. When the column group is the same, the analogous argument uses the largest possible column index $c^\emptyset_{i,j}+1$ and the negative poles. This proves the proposition.
\end{proof}

\subsection{From the planar grid to a toroidal knot grid}\label{sec:closure}
From now on we require that the interior of an empty rectangle contain neither a state coordinate nor a marking. We call the markings of $\mathcal G_p$ \emph{temporary marks}, as we allow arbitrarily many of them in a row or a column.

We first extend $\mathcal G_p$ to a toroidal grid and put in the $O$'s and $X$'s, one of each in every row and column, so as to get a knot. At this stage we still have temporary marks. We then get rid of them one at a time using the $6\times 6$ diagram in Lemma \ref{lem:replacement}. In both steps we keep track of empty rectangles going to and coming from the states of $\mathcal G_p$.

In extending $\mathcal G_p$ to the torus we write $(c,r)$ instead of $(c,-r)$ for a state coordinate. We index a square by its upper left corner.

\begin{figure}[!b]
\centering
\includegraphics[width=.97\linewidth]{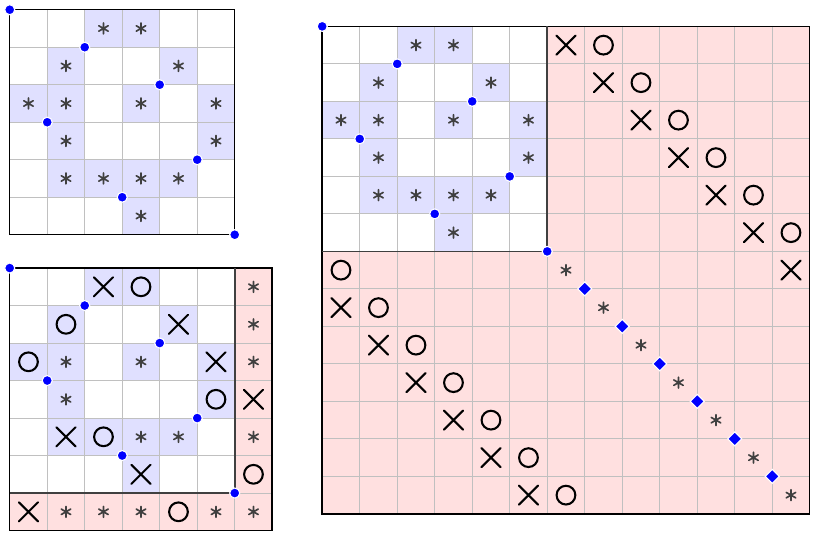}
\caption{The planar grid at upper left, the toroidal construction at right and an alternative closure at lower left. Pink shows the seams, blue squares the original marks, stars the temporary marks, circles the base state and diamonds the added state points.}
\label{fig:seams}
\end{figure}

\begin{lemma}\label{lem:closure}
For $s\ge 2$ there is a toroidal grid diagram $\mathcal G$ of a knot in $S^3$ and an injection $\tau\mapsto\widehat\tau$ from the grid states of $\mathcal G_p$ to those of $\mathcal G$. Every row and column of $\mathcal G$ contains exactly one $O$ and one $X$. For each $\tau$, the lift induces a one-to-one correspondence between empty rectangles from (or to) $\tau$ and those from (or to) $\widehat\tau$.
\end{lemma}

\begin{proof}
We add $s$ rows at the bottom and $s$ columns on the right of $\mathcal G_p$. We have $2s$ horizontal and $2s$ vertical lines before identifying the opposite sides, and $M=2s-1$ of each on the torus.
To $x_\tau$ we add $(j,j)$ for $s\leq j<M$.
For $0\leq i<M$, place the $X$ and $O$ of row $i$ in columns
\begin{equation}\label{eqt:marks}
 X(i)=i+s-1,\qquad O(i)=i+s\pmod M .
\end{equation}
Here and below we take the indices modulo $M$. Neither marking is in the original $(s-1)\times(s-1)$ square. As $i$ runs through $\bbz/M\bbz$, each column gets one $O$ and one $X$. When tracing through the diagram, we can easily see that the diagram represents a knot.
In addition to $\mathfrak M$, put a temporary mark in each square $(k,k)$ for $s-1\leq k<M$. See Figure \ref{fig:seams}.

For the claim about rectangles, we have the following three cases depending the two coordinates of the state that the rectangle swap:

\smallskip\noindent\emph{Case 1. Both coordinates are new.}
Suppose the two coordinates are $(k,k)$ and $(j,j)$, where $s\leq k<j<M$. Two of the four rectangles (going northeast and southwest) contain the temporary marks at $(k,k)$ and $(j,j)$, respectively. The other two (going southeast and northwest) contain the $O$'s at $(k,k-s)$ and $(k+s,k)$, respectively.

\smallskip\noindent\emph{Case 2. One coordinate is new and the other is original.}
Each of the four rectangles contains one of the four marked corner squares of the added $s\times s$ square,
$$
 (s-1,s-1),\quad (s-1,M-1),\quad (M-1,s-1),\quad (M-1,M-1).
$$

\smallskip\noindent\emph{Case 3. Both coordinates are original.}
One of the four rectangles is just the rectangle in the original planar diagram.
Complementing just the row interval gives a rectangle containing the $X$ in each original column it meets, and similarly for the column interval. Complementing both intervals includes the temporary mark at $(M-1,M-1)$.

\smallskip
Hence we have precisely the empty rectangles of $\mathcal G_p$.
Restricting to the original lines recovers $\tau$. Applying Lemma \ref{lem:replacement} successively to the temporary marks finishes the proof.
\end{proof}

Deleting any exterior diagonal mark opens a unit rectangle at the extended identity state, so we use the following local move to remove the temporary marks.

\begin{lemma}\label{lem:replacement}
Let $\mathcal G$ be a toroidal grid with one $O$ and one $X$ in each row and column and with temporary marks in some of the other squares. Then we can remove a temporary mark by adding five rows and five columns. We still have one $O$ and one $X$ in each newly added row and column, and the number of components of the link represented by the new set of $O$ and $X$ marks remains the same. Moreover, we have an injection on grid states, inducing a one-to-one correspondence between empty rectangles from (or to) a state and those from (or to) its image, with corresponding endpoints.
\end{lemma}

\begin{proof}
Suppose we want to get rid of a temporary mark at $(c,r)$. Subdivide the row $r$ and the column $c$ into six rows and six columns, respectively, numbered from $0$ to $5$ starting from the upper left corner.

The horizontal ends in rows $2$ and $3$ stand for the $X$ and $O$ of the original row $r$, respectively, each in its original column. The vertical ends in columns $1$ and $2$ stand for the $O$ and $X$ of column $c$, respectively, each in its original row. Together with the ten markings shown, this gives one $O$ and one $X$ in every row and column. For any other temporary marks in row $r$ or column $c$ use row $0$ or column $0$, respectively.

Tracing through the diagram, the row-$2$ $X$ is still connected to the row-$3$ $O$, while the column-$1$ $O$ is still connected to the column-$2$ $X$, so we did not change the number of link components and in particular a knot remains a knot.

We keep the original state coordinates and add the five blue ones, one on each new horizontal and vertical line. Clearly this gives an injection.

\begin{figure}[!htbp]
\centering
\includegraphics{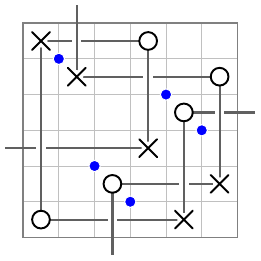}
\caption{The $6\times6$ replacement, with the five new coordinates in blue. The four ends connect to the exterior markings.}
\label{fig:replacement}
\end{figure}

We again check the correspondence of empty rectangles in three cases according to the two coordinates of the given state.

\smallskip\noindent\emph{Case 1. Both coordinates are new.}
The rectangle inside the central $4\times4$ square contains a marking, as seen in Figure \ref{fig:replacement}. Each row and column of this square has its other marking outside it, so complementing just row interval or column interval still gives a blocked rectangle.
Complementing both intervals includes the marking at $(0,0)$.

\smallskip\noindent\emph{Case 2. One coordinate is new and the other is original.}
Draw two lines through the new coordinate, so the $6\times6$ square gets divided into four regions. We see that each region contains a marking. So any rectangle between the two coordinates contains at least one of these regions.

\smallskip\noindent\emph{Case 3. Both coordinates are original.}
The rectangle either contains the entire $6\times6$ square or misses its interior. Thus the only surviving rectangles are the ones miss the $6\times6$ square entirely. After collapsing the new rows and columns gives precisely the original rectangles.
\end{proof}

\subsection{The signed simplicial summand}\label{sec:signs}
Apply Lemma \ref{lem:closure} to $\mathcal G_p$ with the markings $\mathfrak M$ in Proposition \ref{prop: existence of suitable marks}.
Denote the lift of $\tau_\sigma$ by $\widehat\tau_\sigma$.
By the planar calculation and Lemma \ref{lem:closure}, the empty rectangles from $\widehat\tau_\sigma$ are in one-to-one correspondence with the poles in $\sigma$. The rectangle for $p\in\sigma$ ends at $\widehat\tau_{\sigma\setminus\{p\}}$. Moreover, any empty rectangle to $\widehat\tau_\sigma$ starts at the lift of a state in $\mathcal S_\Gamma$.

Orient each simplex using the order of the poles in \eqref{eq: grid state associated to simplex }. We want to choose $g(\sigma)\in\{\pm1\}$ so that $\iota[\sigma]=g(\sigma)\widehat\tau_\sigma$ defines a chain map.
Let $g(\varnothing)=1$. For the $k$-th pole $p$ of $\sigma$, denote by $r_{\sigma,p}$ the rectangle corresponding to deleting $p$.
With $S$ the sign assignment for $\mathcal G$, we need
$$
 g(\sigma)=(-1)^{k-1}S(r_{\sigma,p})\,g(\sigma\setminus\{p\}).
$$
To see that $g$ is well-defined it suffices to interchange two consecutive deletions, say of $p$ and $q$. There are exactly two ways of going from $\widehat\tau_\sigma$ to $\widehat\tau_{\sigma\setminus\{p,q\}}$ by two empty rectangles.
The two products of signs are opposite since $\partial^2\widehat\tau_\sigma=0$. The same holds for the simplicial boundary, so the two choices give the same $g(\sigma)$. Note that the formula also applies to the boundary of a vertex in the augmented complex.

It follows that $\iota$ is an injective chain map as the states $\widehat\tau_\sigma$ are distinct. Moreover, if there is an empty rectangle from $\mathbf x$ to $\widehat\tau_\sigma$, we have $\mathbf x=\widehat\tau_{\sigma'}$ for some $\sigma'\in\Delta_\Gamma$.
In particular, for any grid state $\mathbf x\notin\operatorname{im}\iota$, we have $\pi\partial\mathbf x=0=\partial\pi\mathbf x$.
Hence the projection $\pi$ to the span of the $\widehat\tau_\sigma$'s is also a chain map. This gives $\widetilde C^{\rm Simp}_*(\Delta_\Gamma)$ as a direct summand of $\widetilde{GC}(\mathcal G)$ over $\mathbb Z$.

For any $\sigma\in\Delta_\Gamma$, we can go from $\widehat\tau_\sigma$ to $\widehat\tau_\varnothing$ by $|\sigma|$ empty rectangles. Thus
$$
 (M,A)(\widehat\tau_\sigma)
 =\bigl(M(\widehat\tau_\varnothing)+|\sigma|,
        A(\widehat\tau_\varnothing)\bigr).
$$
As $[\sigma]$ is in degree $|\sigma|-1$, we have a grading shift of $M(\widehat\tau_\varnothing)+1$ in the Maslov grading.
If $\Gamma$ is empty, it suffices to take either state of the fully marked $2\times2$ unknot grid as the image of $[\varnothing]$.
This finishes the proof of Theorem \ref{thm:closure-graph-realization}.

\subsection{Constructing the required knot in the three-sphere}\label{sec:proof}
By Proposition \ref{cor:local}, proved in Section \ref{sec:local}, it suffices to construct a $\calk_n$-knot in $S^3$.

\begin{proof}[Construction for Theorem \ref{thm:main}]
For $n\geq 2$, let $T$ be a triangulation of the mapping cone of a covering map $S^1\to S^1$ of degree $n$. See Figure \ref{fig:cones} for $n=2$ and $3$. Since the cellular boundary map from degree two to degree one is given by multiplication by $n$, we have $H^2(T;\bbz)\cong\bbz/n\bbz$.

Let $V_+$ and $V_-$ be the sets of vertices and facets of $T$, respectively. We define $\Gamma$ by joining $v\in V_+$ and $F\in V_-$ if and only if $v\notin F$. Note that if $v$ is isolated then $T$ is a cone with vertex $v$, and if $F$ is isolated then $T$ is a simplex. In either case we would have $H^2(T;\bbz)=0$.

\begin{figure}[htbp]
\centering
\includegraphics[width=.8\linewidth]{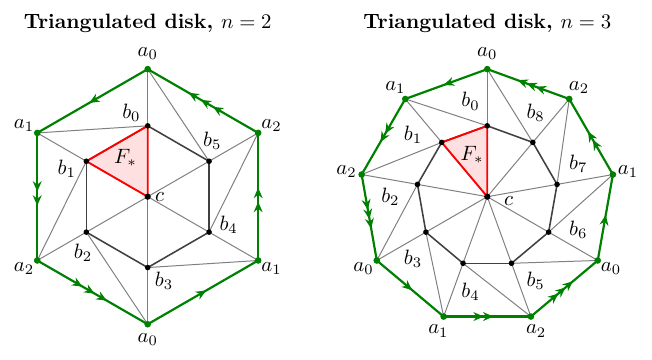}
\caption{Triangulations of the mapping cones for $n=2$ and $3$.
Glue the oriented boundary edges with the same number of arrowheads.}
\label{fig:cones}
\end{figure}

Write $m=|E|$ and $S=(S^0)^{*m}$, with one copy of $S^0$ for each pair of poles. We have an open cover of $S\setminus|\Delta_\Gamma|$ by the open stars of $F_u$, $u\in V_+\cup V_-$. Note that $F_{u_1}\cup\cdots\cup F_{u_k}$ contains two poles of the same edge if and only if two of $u_1,\ldots,u_k$ are joined by an edge.
Hence the intersection of the corresponding open stars is nonempty if and only if $\{u_1,\ldots,u_k\}$ is independent in $\Gamma$.
In this case it is the open star of $F_{u_1}\cup\cdots\cup F_{u_k}$.
In particular, if $N$ denotes the independence complex of $\Gamma$, by the nerve lemma we have
$$
 S\setminus|\Delta_\Gamma|\simeq N.
$$

By Jonsson's construction \cite{Barmak13Stars}, we have $N\simeq\Sigma T$. Indeed, let $A$ be the simplex on $V_+$ and $D$ the union of the closed stars of the vertices in $V_-$ in $N$.
For $F_1,\ldots,F_k\in V_-$, the intersection of their closed stars is the closed star of $\{F_1,\ldots,F_k\}$, since the $F_i$'s are independent and independence is determined by pairs. Hence $D$ is contractible by the nerve lemma. Moreover, $N=A\cup D$ and
$$
 A\cap D=\{\sigma\subseteq V_+\mid \sigma\subseteq F
 \text{ for some } F\in V_-\}=T.
$$
This proves the claim as $A$ and $D$ are contractible subcomplexes.
Now by Alexander duality,
$$
 \widetilde H_{m-5}(\Delta_\Gamma;\bbz)
 \cong \widetilde H^3(S\setminus|\Delta_\Gamma|;\bbz)
 \cong H^2(T;\bbz)\cong\bbz/n\bbz .
$$
Theorem \ref{thm:closure-graph-realization} gives this group as a direct summand of $\wt{GH}(\mathcal G)$.

For a knot grid $\mathcal G$ of size $d$, the extra-basepoint formula gives
\begin{equation}\label{eqt:basepoints}
 \wt{GH}(\mathcal G)\cong\wh{\HFK}(K)\otimes
 \bigl(\bbz_{(0,0)}\oplus\bbz_{(-1,-1)}\bigr)^{\otimes(d-1)}
\end{equation}
by \cite[Proposition 4.22]{MOST} and \cite[Theorem 3.10]{Sarkar11Signs}.
Restrict to the $M-A$ diagonal containing the above $\bbz/n\bbz$-summand.
Since the two generators of the extra factor have the same $M-A$ grading, the restriction of the right-hand side consists of $2^{d-1}$ copies of the corresponding diagonal of $\wh{\HFK}(K)$. For every prime $p\mid n$, the elementary divisor $\bbz/p^{v_p(n)}\bbz$ must occur in this diagonal of $\wh{\HFK}(K)$. Taking the direct sum over $p\mid n$, we get a $\bbz/n\bbz$-summand of $\wh{\HFK}(K)$. Thus $K\in\calk_n$ and Proposition \ref{cor:local} proves the theorem.
\end{proof}

\begin{remark}
For the graph $\Gamma$ constructed above, one can check that, up to a grading shift, the reduced suspension spectrum of $|\Delta_\Gamma|$ is a wedge summand of Manolescu and Sarkar's associated graded tilde spectrum $g\wt{\mathcal X}(\mathcal G,A(\widehat\tau_\varnothing))$ \cite{MS25KnotFloerSpectrum} for the grid in Theorem \ref{thm:closure-graph-realization}.
\end{remark}

\section{Example grid diagrams}\label{sec:examples}

We give three grid diagrams of sizes $38$, $89$, and $132$. The diagrams of sizes $38$ and $132$ give knots in $\calk_2$, while the diagram of size $89$ gives a knot in $\calk_3$. To obtain smaller diagrams, we use seam replacements different from those in the general construction. We provide data so that one can check for torsion directly.

For each of these grids, the data in the archive \cite{CLWexamples}
specify two integral chains $B,Z\in\wt{GC}(\mathcal G)$ and a cochain $\eta$ over $\bbz/n\bbz$ satisfying
\begin{equation}\label{eqt:mod2}
 \partial Z=0,\qquad \partial B=nZ,\qquad
 \delta\eta=0,\qquad \langle\eta,Z\rangle=\pm1\pmod n .
\end{equation}
Since $n[Z]=0$ and evaluation by $\eta$ sends $[Z]$ to $\pm1$ in $\bbz/n\bbz$, the class $[Z]$ generates a $\bbz/n\bbz$-summand of $\wt{GH}(\mathcal G)$.

To check \eqref{eqt:mod2}, it suffices to count the empty rectangles disjoint from the markings that start in the support of $B$ or end in the support of $\eta$, including those going through the boundary.
Indeed, $\partial B=nZ$ implies $\partial Z=0$. The $8\times8$ grid of $6_2$ in Section \ref{sec:toy} illustrates the role of $\eta$.

We list the columns of a state in row order. We number the rows from top to bottom and the columns from left to right, starting at $0$. For example, the state $(2,0,1)$ has coordinates $(2,0)$, $(0,1)$ and $(1,2)$, with the column listed first in each pair.

As for signs, we follow Gallais's construction \cite[Sections 2 and 4]{Gallais08}, which uses the spin extension of the symmetric group $S_m\subset SO(m)$, see also \cite[Section 15.2]{OSS15Grid}.
Write $t_i$ for the standard lift of $(i,i+1)$ and identify the central involution $z$ with $-1$. For $a<b$ put $t_{ab}=t_a\cdots t_{b-2}t_{b-1}t_{b-2}\cdots t_a$, with $t_{a,a+1}=t_a$ and $t_{ba}=z t_{ab}$. 
A state $p$ can be viewed as a permutation from rows to columns. Let $L(1)=1$ and for $p\ne1$ we have
$$
 L(p)=t_{v k}L((v\,k)p),\qquad
 k=\max\{i:p(i)\ne i\},\quad v=p(k).
$$
Let $a,b$ be the columns of the southwest and northeast corners of a rectangle $r$ from $p$, respectively, even when $r$ goes through the boundary. We define $S(r)$ by
\begin{equation}\label{eqt:sign}
 t_{ab}L(p)=S(r)L((a\,b)p).
\end{equation}

\noindent This is \cite[Equation (15.19)]{OSS15Grid} written with left multiplication. An explicit formula for $S(r)$ can be found in the archive \cite{CLWexamples}.

\subsection{A toy example on eight lines}\label{sec:toy}
\begin{figure}[htbp]
\centering
\includegraphics[width=\linewidth]{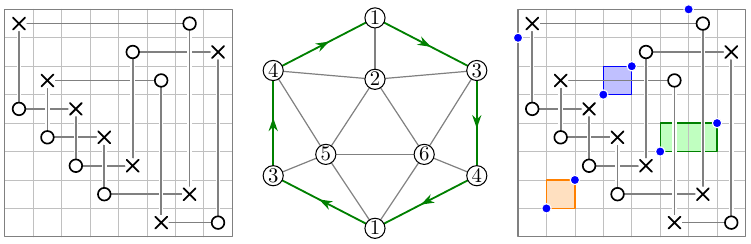}
\caption{$6_2$ (left), triangulated $\bbr P^2$ (center), and $\partial[134]$ (right).
The targets are $[13]$ (blue), $[34]$ (green), and $[14]$ (orange).}\label{fig:six}
\end{figure}

Figure \ref{fig:six} shows an $8\times8$ grid for $6_2$ and a triangulation of $\bbr P^2$.
To obtain the grid state $[F]$ corresponding to a face $F$, start at $(6,0,3,4,5,7,1,2)$ and read the vertices of $F$ in the order $1,3,4,2,5,6$, with corresponding row exchanges $(4,5),(6,7),(2,3),(2,7),(5,6),(3,4)$.
The outgoing empty rectangles of $[F]$ correspond exactly to deletions of one vertex.  With signs chosen as in Section \ref{sec:signs}, the cycle $z=[13]+[34]-[14]$ generates $H_1(\bbr P^2;\bbz)=\bbz/2\bbz$.

In the grid complex, the cycle $z$ bounds. The exchanges for $134$ gives $[134]=(6,0,4,3,7,5,2,1)$ even though $134$ is not a face in the simplicial complex. The three rectangles give $\partial[134]=-z$. 

\subsection{The grid of size 132}
We modify the triangulation in Figure \ref{fig:six} by subdividing the edge $12$ of $\bbr P^2$ at a new vertex $7$ and adjoining $1256,1357,1467$ as tetrahedra.
The resulting complex collapses onto the subdivided surface by removing the free pairs $(1256,125)$, $(126,12)$, $(1357,157)$, $(357,57)$, $(1467,167)$ and $(467,67)$ in this order.
As in Section \ref{sec:proof}, the seven vertices and nine facets give the two parts of $\Gamma$. We assign $19$ pole pairs to the $33$ edges of $\Gamma$ using the following table. In row $v$ and column $f$, we leave a blank if $v\in f$. Otherwise the entry $k$ means $p_e^\pm=p_k^\pm$ for $e=(v,f)$.
$$
\begin{array}{c|rrrrrrrrr}
 &1357&237&247&345&245&236&346&1467&1256\\ \hline
4&1&2&&&&3&&&4\\
1&&6&6&7&8&9&9&&\\
6&5&6&6&7&8&&&&\\
7&&&&7&8&9&9&&10\\
5&&11&11&&&12&12&12&\\
2&13&&&14&&&15&15&\\
3&&&16&&17&&&18&19\\
\end{array}
$$
The distinct entries in row $v$ give the positive poles in $F_v$, and those in column $f$ give the negative poles in $F_f$. Let $\Delta\subset(S^0)^{*19}$ consist of the faces containing no $F_u$.
For example, the nonblank entries in column $245$ are $8,8,8,17$, so $F_{245}=\{p_8^-,p_{17}^-\}$. From rows $2,4,5$ we see that $F_2,F_4,F_5$ have sizes $3,4,2$, respectively, and that the four sets use disjoint coordinates. The boundaries of the simplices on these sets, together with the eight unused zero-spheres, form a join $L_0\cong S^{14}$ in $\Delta$. Its $3\cdot4\cdot2\cdot2\cdot2^8=12{,}288$ facets give the states of $Z$.

\smallskip\noindent\emph{The planar grid.}
There are five groups of rows, six groups of columns and $19$ nonempty blocks in the table. Counting the margin coordinates as well, we have $29$ moving coordinates. Together with the $11$ fixed coordinates they give a planar grid $\mathcal G_p$ of size $40$.

For $\sigma\in\Delta$, we obtain $\tau_\sigma$ from $\tau_\varnothing$ by first making the row exchanges corresponding to $p_k^+\in\sigma$ in increasing row order and then the column exchanges corresponding to $p_k^-\in\sigma$ in decreasing column order, as in \eqref{eq: grid state associated to simplex }.
For instance, the entries of $\tau_\varnothing$ in rows $23$ through $26$ are $8,11,21,33$. Of the eight subsets of $F_2$, only $F_2$ itself changes the northwest rank $R^{NW}_{25,8}$ from $6$ to $5$.
Hence we mark the square in row $25$ and column $8$.

\begin{figure}[htbp]
\centering
\includegraphics[width=.90\linewidth]{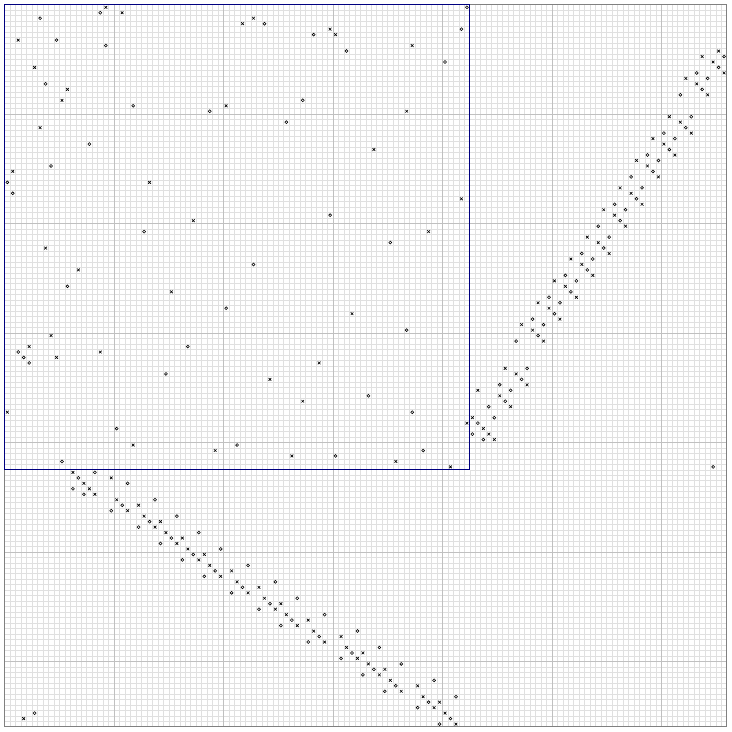}
\caption{The $132\times132$ knot grid, with the original planar boundary outlined.}\label{fig:grid132}
\end{figure}

\smallskip\noindent\emph{Closing the two seams.}
We add one row and one column and identify opposite sides.
We put fifteen temporary markings in the last row and fifteen in the last column. Using $4\times4$ replacements at $28$ of them and $5\times5$ replacements at the other two gives the grid of size $132$ in Figure \ref{fig:grid132}.

\smallskip\noindent\emph{The state lists.}
The archive lists the states of $B$ together with their coefficients, and the supports of $Z$ and $\eta$.

\subsection{The smaller diagrams}\label{sec:small}
We found the two smaller diagrams with the help of Codex.
For the $38\times38$ example in Figure \ref{fig:grid38}, there are $2{,}074{,}732$ states in $Z$, one of which is given by the blue dots.
The archive lists the supports of $B,Z$ and $\eta$. The coefficient of every state in $B$ is $+1$.

\begin{figure}[htbp]
\centering
\includegraphics[width=.9\linewidth]{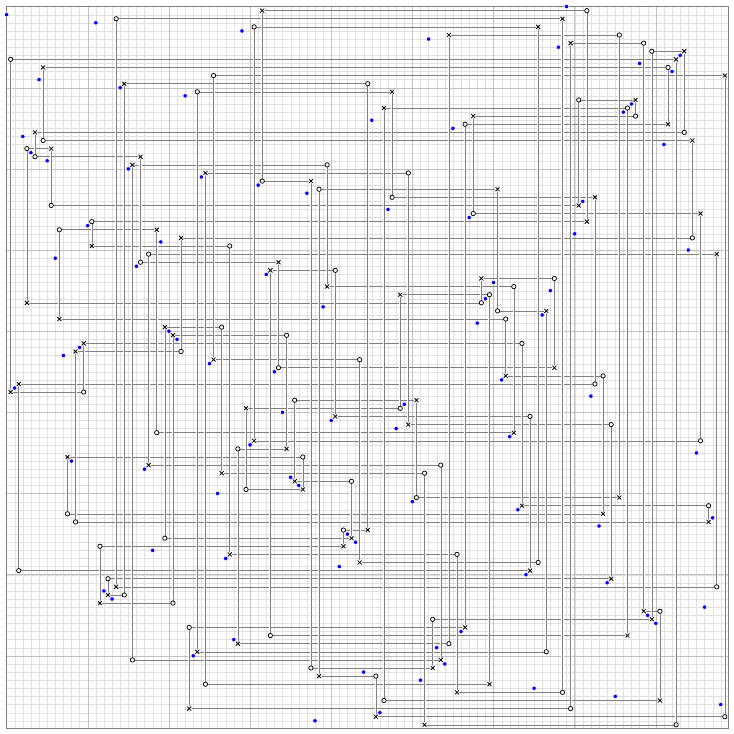}
\caption{The $89\times89$ grid for a $\calk_3$ knot. The blue dots mark the empty-face state $\mathbf{x}_\varnothing$.}
\label{fig:grid89}
\end{figure}

For the $89\times89$ example in Figure \ref{fig:grid89}, we have $Z=\partial B/3$. Starting with the empty-face state $\mathbf x_\varnothing$, we make $36$ exchanges for a state of $Z$ and $37$ for a state of $B$. As $Z$ has $30{,}248{,}991{,}985$ terms, we give a compact description of $B$ and $Z$ with signs, together with the nonzero terms of $\eta$ modulo $3$, in 
the archive \cite{CLWexamples}.

\section{Torsion under connected sum and surgery}\label{sec:surgery}

Fix $n\geq 2$ and let $K$ be any $\calk_n$-knot. The existence of such a knot follows from Section \ref{sec:proof}. We write
$$
 J=K\#4_1,\quad Y_n=S^3_{+1}(J),\quad
 R=\bbz[U],\quad \Lambda=\bbz[U,U^{-1}],\quad C=\CFK^\infty(S^3,K).
$$
Recall that a disk $\phi$ decreases the two filtrations $i,j$ by $n_w(\phi),n_z(\phi)$, respectively, and multiplication by $U$ decreases both by one. We use the connected sum formula in \cite[Theorem 7.1]{OSknot} and omit the overall grading shifts.

\subsection{The figure-eight square and the knot Floer groups}\label{sec:square}
Recall from \cite[Section 2.3]{OS19FigureEight} that $\CFK^\infty(4_1)=\Lambda e\oplus P$, where $\partial e=0$ and $e$ is at $(0,0)$. The other summand $P$ has four generators $a,b,c,d$ at $(1,1),(0,1),(1,0),(0,0)$, respectively, with differential
\begin{equation}\label{eqt:square}
 \partial a=b+c,\qquad \partial b=d,\qquad
 \partial c=-d,\qquad \partial d=0.
\end{equation}
Set $D=C\otimes_\Lambda P$. Then $\CFK^\infty(S^3,J)\simeq C\oplus D$ as bifiltered complexes.

\begin{proof}[Proof of Proposition \ref{cor:pm}]
By the above decomposition, it suffices to compute the contribution from $D$. To do this, we choose the representatives $Ua,b,Uc,d$ at $i=0$. Since $n_z(\phi)\geq 0$ for any holomorphic disk $\phi$ on either factor, the only terms of \eqref{eqt:square} which contribute to $\operatorname{gr}_j$ are
$$
 \partial(Ua)=Ub,\qquad \partial(Uc)=-Ud.
$$
In particular, up to grading shifts we have two copies of
$$
 \operatorname{Cone}\big(U\colon\operatorname{gr}_j C^\circ
 \longrightarrow\operatorname{gr}_j C^\circ\big).
$$
For $\circ=-$, the above map is injective, with cokernel $\operatorname{gr}_j\wh C$. Similarly, for $\circ=+$, it is surjective, with kernel $\operatorname{gr}_j\wh C$. Together with the contribution from $C$ this proves the proposition.
Note that for the hat version $U=0$, so we also have $\wh{\HFK}(S^3,J)\cong\wh{\HFK}(S^3,K)^{\oplus5}$.
\end{proof}

\subsection{Local knots in arbitrary three-manifolds}\label{sec:local}
For any knot $K\subset S^3$, we have $(Y,K_Y)=(Y,O)\#(S^3,K)$, where $O$ denotes the unknot in $Y$.
Choose $w,z$ in the same region of a Heegaard diagram for $Y$ and use the disk bounded by $O$ to normalize the Alexander grading.
For $(Y,O)$ we have $n_w(\phi)=n_z(\phi)$ for any disk $\phi$.
In the connected sum formula we may take all the generators of this factor at $i=j=0$ and put the powers of $U$ on the other factor.
In particular, after taking the $i$-subquotient and passing to $\operatorname{gr}_j$, only disks with $n_w=n_z=0$ contribute on the first factor. Writing $C_K=\CFK^\infty(S^3,K)$ and $C_{K_Y}=\CFK^\infty(Y,K_Y)$, we have for all four versions
\begin{equation}\label{eqt:local}
 \operatorname{gr}_j C_{K_Y}^\circ\simeq
 \widehat{CF}(Y)\otimes_\bbz\operatorname{gr}_j C_K^\circ.
\end{equation}

\begin{proof}[Proof of Proposition \ref{cor:local} and completion of Theorem \ref{thm:main}]
We first show that $\wh{\HF}(Y;\bbq)\neq 0$. By the connected sum formula of \cite[Proposition 6.1]{OS04b}, we may reduce to the prime case.
If $b_1(Y)=0$, this follows from the Euler characteristic \cite[Proposition 5.1]{OS04b}. 
If $Y=S^1\times S^2$, we have $\wh{\HF}(Y)=\bbz^2$. Thus, we only need to prove the case when $Y$ is irreducible with $b_1(Y)>0$. We now apply \cite[Theorem 2.2]{HeddenNi10Small} to a taut surface $F\subset Y$ with $[F]\neq 0$.

In particular, since $\wh{\HF}(Y)$ is finitely generated, we can choose a cycle $x\in\widehat{CF}(Y)$ and a homomorphism $\pi\colon\wh{\HF}(Y)\to\bbz$ such that $\pi([x])=1$.
We may regard $\pi$ as a chain map $\widehat{CF}(Y)\to\bbz$.
Indeed, it is defined on cycles and vanishes on boundaries, and the quotient of $\widehat{CF}(Y)$ by the cycles is free abelian.
We now apply \eqref{eqt:local} to $J$. The map $\pi\otimes 1$ is a left inverse to $y\mapsto x\otimes y$, because $\pi(x)=1$. Thus $\HFK^\circ(S^3,J)$ is a direct summand of $\HFK^\circ(Y,J_Y)$, and Section \ref{sec:square} finishes the proof.
\end{proof}

\subsection{Torsion in three-manifolds}\label{sec:closed}
\begin{proof}[Proof of Theorem \ref{thm:closed}]
We apply the $(+1)$-surgery formula \cite[Theorem 4.1]{OS08IntegerSurgery} to $J=K\#4_1$. As in Section \ref{sec:square}, take $C_J=C\oplus D$. Recall that for $s\in\bbz$ we have
$$
 A_s^+=C_J\{\max(i,j-s)\geq 0\},\qquad B_s^+=C_J\{i\geq 0\}.
$$
There are two maps out of $A_s^+$. The map $v_s^+\colon A_s^+\to B_s^+$ is projection, and $h_s^+\colon A_s^+\to B_{s+1}^+$ is the composition
$$
 A_s^+\longrightarrow C_J\{j\geq s\}
 \xrightarrow{U^s} C_J\{j\geq 0\}\simeq C_J\{i\geq 0\},
$$
where the first map is again projection.

\smallskip\noindent\emph{The two surgery maps.}
Consider the summand $A_s^+(D)=D\{\max(i,j-s)\geq 0\}$ of $A_s^+$. On this summand $v_s^+$ factors through $D\{i\geq 0\}$ and $h_s^+$ through $D\{j\geq s\}$. Both complexes are contractible over $R$ given by the following homotopies
$$ H_i(d)=b,\quad H_i(c)=a,\qquad H_j(d)=-c,\quad H_j(b)=a,$$
with all other values zero, where $H_i$ preserves $i$-filtration and $H_j$ preserves $j$. 
We slightly abuse the notation and use $H_i,H_j$ also for $1\otimes H_i,1\otimes H_j$ on $D$.
In particular, $H_i$ contracts $D\{i\geq 0\}$ and $H_j$ contracts $D\{j\geq s\}$. We may therefore take the surgery map to be zero on $\bigoplus_s A_s^+(D)$ up to chain homotopy.

\smallskip\noindent\emph{The corner calculation.}
Put all powers of $U$ on $C$ and take $p\in\{a,b,c,d\}$. Consider the map
$$
 \begin{aligned}
 Q_{r,t}=D\{i\leq r,j\leq t\}&\longrightarrow C\{i=r,j=t\},\\
 x\otimes p&\longmapsto
 \begin{cases}
 x & i(x)=r,\ j(x)=t,\ p=d,\\
 0 & \text{otherwise}.
 \end{cases}
 \end{aligned}
$$
It is a chain map since only $d$ occurs over $(r,t)$ and neither filtration on $C$ increases.

To see that the kernel is acyclic, first consider the subcomplex given by $i(x)<r$. We can use $H_j$ to contract it, as $H_j$ preserves $j$ and $i(p)\leq 1$. Modulo this subcomplex we are left with
$$
 x\otimes b,\quad x\otimes d,\qquad i(x)=r,\quad j(x)<t.
$$
Here we can use $H_i$. Thus the projection is a quasi-isomorphism.

\smallskip\noindent\emph{The plus and hat groups.}
Recall that $D$ is contractible. From $A_s^+(D)=D/Q_{-1,s-1}$ and the corner calculation we get
$$
 H_*(A_s^+(D))\cong H_*(Q_{-1,s-1})[1]\cong \wh{\HFK}(S^3,K,s)[1].
$$
Here the first isomorphism is the connecting homomorphism. For the second one we use
$$
 C\{i=0,j=s\}\xrightarrow{U} C\{i=-1,j=s-1\}.
$$
As $UQ_{-1,s-1}\subset Q_{-2,s-2}$, the image of $U$ projects to zero at the corner. Projecting to $\bigoplus_s A_s^+(D)$ in the cone gives an $R$-linear retraction
$$
 \HF^+(Y_n)\longrightarrow T=\bigoplus_{s\in\bbz}\wh{\HFK}(S^3,K,s),
 \qquad UT=0.
$$

For the hat version \cite[Section 4.3]{OS08IntegerSurgery}, $H_i$ and $H_j$ also contract $D\{i=0\}$ and $D\{j=s\}$, respectively. We compute $\wh A_s(D)=Q_{0,s}/Q_{-1,s-1}$ by the cone of $Q_{-1,s-1}\hookrightarrow Q_{0,s}$. Under the corner projections this inclusion becomes $0\colon C\{i=-1,j=s-1\}\to C\{i=0,j=s\}$.
The two cones are quasi-isomorphic, so we split off two copies of $T$ in $\wh{\HF}(Y_n)$ after summing over $s$, up to shifts.

\smallskip\noindent\emph{The minus group.}
By \cite[Lemma 4.4]{OS04a}, we have an exact sequence
$$
 \HF^\infty(Y_n)\xrightarrow{f}\HF^+(Y_n)
 \xrightarrow{g}\HF^-(Y_n)\xrightarrow{h}\HF^\infty(Y_n).
$$
Recall that $\HF^\infty(Y_n)\cong\Lambda$ \cite[Theorem 10.3]{OS04b}. In particular, $\operatorname{im}h$ is free over $\bbz$ and $\operatorname{im}g$ is a direct summand of $\HF^-(Y_n)$ over $\bbz$. To see that $T$ is a summand of $\operatorname{im}g$, let $\pi\colon\HF^+(Y_n)\to T$ be the retraction above. For any $x\in\HF^\infty(Y_n)$ we have $\pi f(x)=U\pi f(U^{-1}x)=0$ as $UT=0$. Thus we can define the desired retraction by $g(y)\mapsto\pi(y)$.

\smallskip\noindent\emph{The connected sum with a surface product.}
Let $\mathfrak s$ be the torsion $\mathrm{Spin}^c$ structure on $P_g=\Sigma_g\times S^1$ and use the same notation for its extension to $\widetilde Y=Y_n\#P_g$. For the hat version we use a free summand in $\wh{\HF}(P_g)$ as in Section \ref{sec:local}.
Recall that $Y_n$ is an integral homology sphere, so $CF^\infty(Y_n)$ is chain homotopy equivalent to $\Lambda$ over $\Lambda$.

It follows from \cite[Theorem 6.2]{OS04b} that
$$
 \HF^\infty(\widetilde Y,\mathfrak s)\cong
 H_*(CF^\infty(Y_n)\otimes_\Lambda CF^\infty(P_g,\mathfrak s))
 \cong\HF^\infty(P_g,\mathfrak s).
$$
Now $\HF^\infty(P_g,\mathfrak s)$ contains $(\bbz/n\bbz)[U,U^{-1}]$ as a summand for $g\ge 2n-1$ by \cite[Corollary 1.8]{FVME25Lefschetz}.

Because $\mathfrak s$ is a torsion class, so $CF^\infty$ has a relative $\bbz$-grading. In this grading $CF^-$ is bounded above and $CF^+$ is bounded below. Hence the exact sequence above gives
$$
 \HF^\infty_k(\widetilde Y,\mathfrak s)\cong
 \begin{cases}
 \HF^+_k(\widetilde Y,\mathfrak s)& k\gg 0,\\
 \HF^-_k(\widetilde Y,\mathfrak s)& k\ll 0.
 \end{cases}
$$
By $U$-periodicity, both $\HF^+$ and $\HF^-$ inherit the $\bbz/n\bbz$-summand, and the same goes for $P_g$.

\smallskip\noindent\emph{Local knots.}
As in Section \ref{sec:local}, write $(\widetilde Y,K_0)=(\widetilde Y,O)\#(S^3,K_0')$. We apply the same argument to the second factor of \eqref{eqt:local}. It suffices to see that $\HFK^\circ(S^3,K_0')$ has a $\bbz$-summand for each $\circ$.

For the hat version this follows from $\chi(\wh{\HFK}(S^3,K_0'))=1$, and for $\circ=\infty$ from \eqref{eqt:infinity}. Put $C'=\CFK^\infty(S^3,K_0')$. Since $|j-i|$ is bounded on the generators of $C'$, for $N\gg 0$ we have
$$
 \begin{aligned}
 H_*(C'\{i\leq 0,j=-N\})&=H_*(C'\{j=-N\})\cong\wh{\HF}(S^3)=\bbz,\\
 H_*(C'\{i\geq 0,j=N\})&=H_*(C'\{j=N\})\cong\wh{\HF}(S^3)=\bbz.
 \end{aligned}
$$
\end{proof}

\begin{proof}[Proof of Corollary \ref{cor:SWF}]
By \cite[Corollary 1.2.4]{LM18}, the reduced integral homology of the underlying spectrum $SWF(Y_n)$ is isomorphic to $\wh{\HF}(Y_n)$ up to a grading shift.
This group has torsion, whereas a wedge of sphere spectra has free integral homology. Forgetting the $S^1$-action sends an equivariant wedge of representation spheres to a wedge of sphere spectra.
\end{proof}

\end{document}